\documentclass[pdflatex,sn-basic,Numbered]{sn-jnl}
\usepackage{amsmath,amssymb,amsfonts,graphicx,booktabs,mathrsfs}
\theoremstyle{thmstyleone}
\newtheorem{theorem}{Theorem}
\newtheorem{lemma}{Lemma}

\theoremstyle{thmstyletwo}
\newtheorem{remark}{Remark}
\theoremstyle{thmstylethree}
\newtheorem{assumption}{Assumption}

\begin{document}
\title[A high-frequency-based Gaussianity test]{A high-frequency-based Gaussianity test for a class of L\'evy driven mixed moving average processes}
\author[1]{\fnm{Chris M.} \sur{Nørgaard}}
\email{chrismn@math.aau.dk}

\author*[1]{\fnm{Orimar} \sur{Sauri}}
\email{osauri@math.aau.dk}
\affil[1]{\orgdiv{Department of Mathematical Sciences}, \orgname{Aalborg University}, \orgaddress{\country{Denmark}}}
\abstract{This paper develops tests for Gaussianity in a class of L\'evy-driven mixed moving average processes under in-fill and long-span sampling schemes. Our main examples are standard and periodic trawl processes. The tests are based on ratios of power variations. Under the Gaussian null, we establish a joint central limit theorem whose asymptotic covariance matrix is independent of the model parameters. Our simulation study shows that the proposed tests exhibit good finite-sample properties under both short- and long-memory dependence. Finally, an application to deseasonalised electricity-load data reveals departures from Gaussianity in all twelve quarters considered.}
\maketitle

\section{Introduction}
This paper develops a Gaussianity test for a class of L\'evy-driven mixed moving average (MMA from now on) processes that can be represented as 
$$X_{t}=\int_{A_{t}}f(t-s,x)L(\mathrm{d}s,\mathrm{d}x), \,\,t\in\mathbb{R},$$
where $L$ is a homogeneous Lévy basis on $\mathbb{R}^{2}$, $f$ a deterministic kernel, and $A_t\subset(-\infty,t]\times\mathbb{R}$ a Borel set with finite Lebesgue measure. The process $X$ is infinitely divisible in the sense of \cite{BNMaej06} (see also \cite{BNSauSzoz17}) and in the special situation when $A_t=A+(t,0)$, $X$ is also strictly stationary. The set $A_t$ is known in the literature as an {\it ambit set} and determines, together with $f$, how the past shocks of $L$ influence the current state of the process. Well-known members of this family are classical L\'evy-driven moving averages, trawl processes, and superpositions of Ornstein–Uhlenbeck (supOU from now on) type
processes. See \cite{BNLundShepVerr14,BNShp02,BNBEnthVeraat18,BN01} for more details.

MMA processes provide a flexible framework for modelling temporal dependence while allowing for both Gaussian and non-Gaussian specifications via the driving L\'evy basis. These features are reflected in their applications in finance, where supOU processes have been used to describe stochastic volatility (\cite{CuratoSterlzer19}), while trawl processes have served in the modelling of discrete price movements (\cite{ShephardYang16}) and, more recently, spot prices in electricity markets (\cite{Veraart24}). Beyond finance, integer-valued trawl processes have also found applications in queueing theory (\cite{BNLundShepVerr14,SauriVeraart23}).

A natural statistical question in this framework is whether the Gaussianity of $X$ can be assessed from discrete observations of the process. In the context of trawl processes, \citet{SauriVeraart23} identify a difference in the asymptotic behaviour of the realised quarticity based on long-span and high-frequency observations: after suitable normalization, it converges to a finite and positive constant under Gaussianity and diverges otherwise. This observation suggests that high-frequency increments can provide information about the Gaussianity of $X$ and serves as the main motivation for this work. Our approach is based on power variations of such increments and is closely related to the ratio statistics introduced by \citet{BNShp06}. Specifically, under the same sampling scheme as in \citet{SauriVeraart23}, we show that power variations of order greater than two exhibit two distinct asymptotic regimes depending on whether  $X$ is Gaussian or not. We exploit this difference to construct formal tests of Gaussianity for MMA processes. 

We investigate the finite-sample properties of the proposed testing procedures through a simulation study covering different dependence structures and sampling regimes, assessing their empirical size and power relative to existing testing procedures. Finally, we illustrate their applicability using high-frequency electricity-load data from the Germany--Luxembourg bidding zone.

Gaussianity testing under high-frequency sampling has also been considered in several other settings. For discretely observed L\'evy-driven stochastic differential equations, \citet{LeeMasuda10} develop a Jarque--Bera-type test for the Gaussianity of the driving L\'evy process based on Euler residuals. The asymptotic behaviour of skewness and kurtosis statistics under high-frequency sampling has also been studied by \citet{BaldiEtAl08}, who establish a multivariate central limit theorem for such statistics constructed from wavelet coefficients of stationary random fields. The limiting distributions of these types of statistics can, however, be sensitive to the dependence structure of the underlying process. For instance, \citet{Boutahar10} shows that the usual chi-squared limiting distribution of the Jarque--Bera statistic does not hold for certain long-memory linear processes. In the setting of MMA processes, the construction of Gaussianity tests must therefore account for both the temporal dependence of the observations and the asymptotic regime induced by high-frequency sampling.

The remainder of the paper is organized as follows. Section~\ref{sec:preliminaries} introduces the model and notation. Section~\ref{sec:PV_and_the_test_for_gaussianity} develops the asymptotic theory for power variations and presents the Gaussianity tests. Section~\ref{sec:simulation} reports the simulation study, and Section~\ref{sec:empirical_application} contains the empirical application. Section~\ref{sec:conclusion} concludes, with proofs collected in the final section.

\section{Preliminaries}\label{sec:preliminaries}

The purpose of this section is to fix the notation, introduce the
model together with the basic assumptions imposed on it, and recall
several foundational notions and results employed throughout the paper.

\subsection{Basic probabilistic concepts \label{subsec:Linear-fractional--stable}}

Throughout the paper, $(\Omega,\mathcal{F},\mathbb{P})$
denotes a complete probability space. The notations $\overset{\mathbb{P}}{\longrightarrow}$ and $\overset{d}{\longrightarrow}$
stand for convergence in probability and convergence in distribution
of (real) random vectors, respectively. Given a sequence of random
vectors $(\xi_{n})_{n\ge1}$ , we write $\xi_{n}=\mathrm{o}_{\mathbb{P}}(1)$
whenever $\xi_{n}\overset{\mathbb{P}}{\longrightarrow}0$, while $\xi_{n}=\mathrm{O}_{\mathbb{P}}(1)$
indicates that the sequence $(\xi_{n})_{n\ge1}$ is bounded in probability.
Let $(H^{n}_t)_{t\geq0,n\in\mathbb{N}}$ be a sequence
of stochastic processes. We shall write $H^{n}\overset{u.c.p.}{\longrightarrow}H$
to denote uniform convergence on compact sets in probability toward
the process $H$. 

We recall to the reader that a real-valued random field $L=\{L\left(A\right):A\in\mathcal{B}_{b}(\mathbb{R}^{d})\}$
on $\left(\Omega,\mathcal{F},\mathbb{P}\right)$ is called a \textit{homogeneous
	Lévy basis} if it is an infinitely divisible (ID for short) independently
scatterred random measure such that
\begin{equation}\label{Levy-Kintchine_form}
	\mathbb{E}(\exp(\mathbf{i}zL(A)))=\exp(\mathrm{Leb}(A)\psi(z)),\,\,\forall\,A\in\mathcal{B}_{b}(\mathbb{R}^{d}),z\in\mathbb{R},
\end{equation}
where $\mathrm{Leb}$ and $\mathcal{B}_{b}(\mathbb{R}^{d})$  denote the Lebesgue measure on $\mathbb{R}^{d}$ and the bounded Borel sets of $\mathbb{R}^{d}$, respectively. Furthermore,
\begin{equation}
	\psi(z):=\mathbf{i}\gamma z-\frac{1}{2}\sigma^{2}z^{2}+\int_{\mathbb{R}\backslash\{0\}}(e^{\mathbf{i}zx}-1-\mathbf{i}zx\mathbf{1}_{\rvert x\rvert\leq1})\nu(\mathrm{d}x),\label{chexpdef}
\end{equation}
with $\gamma\in\mathbb{R},$ $\sigma\geq0$ and $\nu$ a Lévy measure,
i.e. $\int_{\mathbb{R}\backslash\{0\}}(1\land\rvert x\rvert^{2})\nu(\mathrm{d}x)<\infty$ and $\nu$ charges $0$ at ${0}$.
We will refer to the ID random variable with characteristic triplet
$\left(\gamma,\sigma,\nu\right)$ as the \textit{Lévy seed} of $L$, and
it will be denoted by $L'$. As it is costumary, $\left(\gamma,\sigma,\nu\right)$
will be called the \textit{characteristic triplet} of $L$ and $\psi$
its \textit{characteristic exponent}.

\subsection{The model and basic assumptions}
Throughout this work, we consider the \textit{mixed moving average} (MMA from now on) process  
\begin{equation}\label{model_mma}
    X_{t}=\int_{A_{t}}f(t-s,x)L(\mathrm{d}s,\mathrm{d}x), \,\,t\in\mathbb{R},
\end{equation}
where $L$ is a homogeneous Lévy basis on $\mathbb{R}^{2}$ with characteristic
triplet $(\gamma,\sigma,\nu)$. $L$ will be termed as \textit{background driving Lévy basis}. In addition, $A_t:=A+(t,0)$, with $A\subset(-\infty,0]\times\mathbb{R}$ with  $0<\mathrm{Leb}(A)<\infty$. To avoid trivial situations, we will always assume that $L$ is purely stochastic, i.e. $\sigma^2+\nu(\mathbb{R})>0$. Note that the stochastic integral in \eqref{model_mma} is defined in the sense of \cite{RajputRosinski89}. Thus, for the rest of this work, we assume that $f$ is a measurable function satisfying the following three conditions
\begin{equation}\label{kernel_existence}
   \begin{aligned}i)\,&\sigma^{2}\int_{-A}\rvert f(s,x)\rvert^{2}\mathrm{d}x\mathrm{d}s<\infty;\\ii)\,&\int_{\mathbb{R}}\int_{-A}(1\wedge\rvert yf(s,x)\rvert^{2})\mathrm{d}x\mathrm{d}s\nu(\mathrm{d}y)<\infty;\\iii)\,&\int_{-A}\rvert\gamma f(s,x)+\int_{\mathbb{R}}[\tau(yf(s,x))-f(s,x)\tau(y)]\nu(\mathrm{d}y)\rvert\mathrm{d}x\mathrm{d}s <\infty,
\end{aligned}
\end{equation}
where $\tau(x):=x\textbf{1}_{\rvert x\rvert\leq1}$. As we pointed out in the introduction, $X$ is  infinitely divisible and strictly stationary.

In what is left of this paper, we will assume that $A$ is a \textit{trawl set}, that is,

\begin{equation}
	A=\left\{ (r,y):r\leq0,0\leq y\leq a(-r)\right\},\label{eq:trawlset}
\end{equation}
in which $a:\mathbb{R}^{+}\rightarrow\mathbb{R}^{+}$ is a non-increasing,
continuous, and integrable function. When $f(s,x)=p(s)$, for some periodic continuous function $p$, $X$ is usually known as \textit{periodic trawl process}, and when $f\equiv1$, it is simply called \textit{trawl process}. For a detailed exposition on the basic properties of trawl and related processes
we refer to \cite{BNLundShepVerr14}, \cite{BNBEnthVeraat18}, and \cite{Veraart24}.

\medskip
\noindent\textbf{Examples of trawl specifications.}
We introduce the two trawl functions used later in the simulations and illustrate how periodicity modifies their dependence structures. For an ordinary trawl process with a finite second moment, the autocorrelation is determined by the overlap of the trawl sets. In particular, for $h\geq0$, the auto-correlation function of $X$ can be written as
\begin{equation}\label{eq:trawl-correlation}
 \rho(h)=\frac{\operatorname{Leb}(A\cap A_h)}{\operatorname{Leb}(A)}
 =\frac{\int_h^\infty a(u)\,\mathrm du}{\int_0^\infty a(u)\,\mathrm du}.
\end{equation}
For the \emph{exponential trawl}, $a(u)=e^{-\lambda u}$ with $\lambda>0$, this yields $\rho(h)=e^{-\lambda h}$, so dependence decays exponentially. By contrast, the \emph{supGamma trawl},
\begin{equation}\label{eq:supgamma-example}
 a(u)=\left(1+\frac{u}{\alpha}\right)^{-H},\qquad \alpha>0,\ H>1,
\end{equation}
has $\rho(h)=(1+h/\alpha)^{1-H}$. Its polynomial decay gives long memory when $1<H\leq2$, while $H>2$ gives short memory. These specifications therefore allow us to examine our proposed test under different rates of dependence
decay; see \cite{BNLundShepVerr14,BNBEnthVeraat18}.

For the periodic trawl process, we use a deterministic $\tau$-periodic kernel
$p$. In this situation, it has been shown in \cite{Veraart24} that the auto-correlation of the process can be written
\begin{equation}\label{eq:periodic-trawl-correlation}
 \rho_p(h)=\frac{\int_0^\infty p(u)p(u+h)a(u+h)\,\mathrm du}
 {\int_0^\infty p(u)^2a(u)\,\mathrm du}
 =c(h)\frac{\int_h^\infty a(v)\,\mathrm dv}
 {\int_0^\infty a(v)\,\mathrm dv},
\end{equation}
where $c$ is a periodic function such that $c(0)=1$.
Thus, for exponential and supGamma trawls, the respective correlation functions take the forms $c_{\mathrm E}(h)e^{-\lambda h}$ and $c_{\mathrm S}(h)(1+h/\alpha)^{1-H}$. The periodic component changes the shape of the autocorrelation while the trawl function governs its overall decay. As a concrete example, taking $p(u)=\sin(2\pi u/\tau)$ gives, in the exponential case,
\begin{equation}\label{eq:c-exponential-example}
 c_{\mathrm E}(h)=\cos\!\left(\frac{2\pi h}{\tau}\right)
 +\frac{\lambda\tau}{4\pi}\sin\!\left(\frac{2\pi h}{\tau}\right).
\end{equation}
Our simulations use a Fourier kernel with several harmonics rather than this single-sine illustration.

\section{Power variations and a test for Gaussianity}
\label{sec:PV_and_the_test_for_gaussianity}
Suppose that we are given equidistant high-frequency observations
of the process $X$ in \eqref{model_mma}, say $(X_{i\Delta_{n}})_{i=0}^{n}$. We are interested on testing whether $X$ is a Gaussian process or not. More specifically, our goal is to test the hypothesis
\begin{equation}
\mathcal{H}_{0}:\,\nu(\mathbb{R})=0,\label{eq:null}
\end{equation}
versus 
\begin{equation}
\mathcal{H}_{a}:\,\nu(\mathbb{R})\in(0,\infty],\label{eq:alternative}
\end{equation} based on the power variation
\[
V^{n}_{p}(t):=\frac{1}{n}\sum^{[nt]}_{i=1}\rvert\Delta^{n}_{i}X\rvert^{p},\,\,p>0,
\]
where $\Delta^{n}_{i}X:=X_{i\Delta_{n}}-X_{(i-1)\Delta_{n}}$. Before introducing our test statistic, let us study the first order asymptotics of $V^{n}_{p}$. We do this under the following set-up:
\begin{assumption}\label{as:trawl}  The sampling scheme satisfies that $\Delta_n\to0$ and $n\Delta_n\to\infty$, as $n\to\infty$. Furthermore, the trawl function is Lipschitz continuous.
\end{assumption} 
We also require the following regularity condition of the kernel function $f$.
\begin{assumption}[${\bf{K}}_p$]\label{as:kernel} $f$ is continuous and for a given $p\geq2$ there is $\varepsilon>0$, such that 
$$ \int_{0}^\infty\rvert f(s,a(s))\rvert^{p+\varepsilon}\rvert a\rvert(\mathrm{d}s)<\infty.$$
Furthermore,  there exists a measurable and locally bounded function $g:\mathbb{R}^2\to\mathbb{R}^+$, such that for all $h>0$,
$$\rvert f(s+h,x)-f(s,x)\rvert\leq hg(s,x), \,\,\text{a.a.}\,(x,s)\in[0,\infty)^2,$$
and 
$$\int_{-A}\rvert g(s,x)\rvert^{p+\varepsilon}\mathrm{d}x\mathrm{d}s<\infty.$$
\end{assumption} 
\begin{remark}
    Assumption \ref{as:trawl} is standard in the literature. See for instance \cite{SauriVeraart23,Sauri25,PakkaPassOSauriVer20}. It covers, in particular, exponential and supGamma trawls. On the other hand, \hyperref[as:kernel]{Assumption ${\bf{K}}_p$} is sufficiently flexible to accommodate standard and periodic trawl processes. It also covers the supOU kernel and some families of unbounded kernels.
\end{remark}
Below we use the notation 
\begin{equation}\label{integral_lim_a_f}
    I_p(f,a):=\int^{a(0)}_{0}\rvert f(0,x)\rvert^{p}\mathrm{d}x+\int^{\infty}_{0}\rvert f(s,a(s))\rvert^{p}\rvert a\rvert(\mathrm{d}s),
\end{equation}
which is finite thanks to \hyperref[as:kernel]{Assumption ${\bf{K}}_p$}.
\begin{theorem}\label{LLNVp} Let Assumptions \ref{as:trawl} and \hyperref[as:kernel]{${\bf{K}}_p$} hold. Suppose in addition that  $\int_{\rvert u\rvert>1}\rvert u\rvert^{p+\varepsilon}\nu(\mathrm{d}u)<\infty$
for some $\varepsilon>0$. Then, as $n\rightarrow\infty$
\[
\frac{1}{\Delta_{n}}V^{n}_{p}(t)\overset{u.c.p}{\longrightarrow}\mathfrak{K}_{p}I_p(f,a)t,
\]
where
\[
\mathfrak{K}_{p}=\begin{cases}
\int_{\mathbb{R}}\rvert y\rvert^{p}\nu(\mathrm{d}y)  & \text{if }p>2;\\
\sigma^{2}+\int_{\mathbb{R}}\rvert u\rvert^{2}\nu(\mathrm{d}u) & \text{if }p=2.
\end{cases}
\]
If $X$ is Gaussian, we further have that
\[
\frac{1}{\Delta^{p/2}_{n}}V^{n}_{p}(t)\overset{u.c.p}{\longrightarrow}(\sigma^{2}I_2(f,a))^{p/2}\mathfrak{m}_{p}t,
\]
where $\mathfrak{m}_{p}=\mathbb{E}(\rvert Z\rvert^{p}) $, with $Z\sim\mathcal{N}(0,1)$.
\end{theorem}

Note that if $I_p(f,a)$ does not vanish,  $\mathfrak{K}_{p}=0$ for  $p>2$ if, and only if, \eqref{eq:null} is satisfied. Equivalently,
$\mathfrak{K}_{p}=0$ if, and only if, $X$ is Gaussian. These observations along with Theorem \ref{LLNVp} motivate the use of the statistic  
\begin{equation}\label{def_Tn}
    U^{n}_{p}:=\frac{V^{n}_{2p}(1)}{[V^{n}_{p}(1)]^{2}},
\end{equation}
to test for normality in our sampled data. Indeed, assume that $I_p(f,a)>0$. Then, by Theorem \ref{LLNVp}, if \eqref{eq:null} holds, then $U_p^n\overset{\mathbb{P}}{\rightarrow}\frac{\mathfrak{m}_{2p}}{(\mathfrak{m}_{p})^{2}}$. Otherwise, $U^{n}_{p}\overset{\mathbb{P}}{\rightarrow}+\infty$ as $n\to\infty$. Therefore, a large value for $U_p^n$ can be taken as an indication that the sampled process is unlikely to be normally distributed.
\begin{remark}
  Assumption \hyperref[as:kernel]{${\bf{K}}_p$} does not rule out the possibility that  $I_p(f,a)=0$. However, if this holds, then for almost all $x\geq0$, the mapping $s\in\mathbb{R}\mapsto f(s,x)\mathbf{1}_{-A}(s,x)$ is locally Lipschitz with derivative bounded by $g\mathbf{1}_{-A}$. Hence, under the assumptions of Theorem \ref{LLNVp}, it follows from Theorem 3.1 in \cite{BasseRosinski13} that $X$ has absolutely continuous paths. In this situation, the natural normalization of $V_p^n(t)$
is expected to be $\Delta_n^{-p}$ under both hypotheses.
However, this case requires a separate analysis, which is beyond
the scope of the present paper. For simplicity, we restrict
ourselves to the case $I_p(f,a)>0$.
\end{remark}

We derive the asymptotic properties of $U^{n}_{p}$ under the following assumption, which is a slight strengthening of Assumption \hyperref[as:kernel]{${\bf{K}}_2$}:
\begin{assumption}[${\bf{CLTK}}$]\label{as:cltkernel} Assumption \hyperref[as:kernel]{${\bf{K}}_2$} holds with $\varepsilon=0$ and for almost all $(s,x)$, $g(s,x)\equiv \bar{g}(x)$, for some measurable function $\bar{g}$.
\end{assumption} 
In the next result we use the notation 
\begin{equation}\label{def_test}
    T_p^n:=\sqrt{n}\{U^{n}_{p}-\frac{\mathfrak{m}_{2p}}{(\mathfrak{m}_{p})^{2}}\}.
\end{equation}
\begin{theorem}\label{CLT}Let Assumptions \ref{as:trawl} and \hyperref[as:cltkernel]{${\bf{CLTK}}$} hold and suppose that $n\Delta_n^2\to0$, as $n\to\infty$. Then, under \eqref{eq:null}, for every $d\in\mathbb{N}$ and $\mathbf{p}=(p_{1},\ldots,p_{d}),$
with $p_{i}\geq2$, $p_{i}\neq p_{j}$, it holds that 
\[(T^n_{p_{1}},\ldots,T^n_{p_{d}})\overset{d}{\rightarrow}\mathcal{N}(\mathbf{0},\Sigma_{\mathbf{p}}),\]
with

\[
\Sigma_{\mathbf{p}}^{k,l}=\frac{1}{\mathfrak{m}^{2}_{p_{k}}\mathfrak{m}^{2}_{p_{l}}}\mathrm{Cov}(\rvert Z\rvert^{2p_{k}}-2\frac{\mathfrak{m}_{2p_{k}}}{\mathfrak{m}_{p_{k}}}\rvert Z\rvert^{p_{k}},\rvert Z\rvert^{2p_{l}}-2\frac{\mathfrak{m}_{2p_{l}}}{\mathfrak{m}_{p_{l}}}\rvert Z\rvert^{p_{l}}),\,\,\,Z\sim\mathcal{N}(0,1).
\]

\end{theorem} 

\section{Simulation study}\label{sec:simulation}
We investigate finite-sample size and power of the proposed Gaussianity tests under periodic trawl dependence, varying the trawl function, sampling interval and L\'evy seed. We first describe the simulated processes, then the testing procedures and Monte Carlo implementation, before presenting the empirical results.

\subsection{Simulation design}
For the trawl set in \eqref{eq:trawlset}, we use the periodic kernel
$f(s,x)=h(s)$ with period $7$ and three Fourier harmonics,
\begin{equation}\label{eq:fourier}
h(u)=a_0+\sum_{k=1}^{3}\left\{a_k\cos\!\left(\frac{2\pi ku}{7}\right)
   +b_k\sin\!\left(\frac{2\pi ku}{7}\right)\right\}.
\end{equation}
To examine the effect of different dependence regimes within this periodic specification, we consider two trawl functions: the exponential $a_{\mathrm E}(u)=\exp(-0.055u)$, corresponding to short memory, and the supGamma $a_{\mathrm S}(u)=(1+u/1.2)^{-1.264}$, corresponding to long memory, for $u\geq0$. The choice of parameters is motivated by the electricity-price application in \citet{Veraart24}, from which we adopt the decay parameters of the trawl functions, while the Fourier coefficients reported in Table~\ref{tab:periodic-parameters} are chosen to approximate the seven-unit periodic autocorrelation pattern observed in that study.

\begin{table}[!ht]
\centering
\caption{Fourier coefficients specifying the periodic weights used in the
simulation.}
\label{tab:periodic-parameters}
\footnotesize
\setlength{\tabcolsep}{1.9pt}
\begin{tabular}{lrrrrrrr}
\toprule
Trawl & $a_0$ & $a_1$ & $a_2$ & $a_3$ & $b_1$ & $b_2$ & $b_3$ \\
\midrule
Exponential & 1.00000000 & $-0.51267831$ & $-0.42778799$ & $-0.05953371$ & 0.65251445 & $-0.39015400$ & $-0.42897939$ \\
supGamma & 1.00000000 & 0.28387767 & 0.15336456 & $-0.27078091$ & 0.66702080 & $-0.50238880$ & 0.04475043 \\
\bottomrule
\end{tabular}
\end{table}

For each of the two dependence specifications, we consider four non-Gaussian L\'evy seeds $Z'_j$, which are mixed with an independent standard Gaussian seed $G'$ to obtain different forms and strengths of non-Gaussianity according to
\begin{equation}\label{eq:seedmix}
L'_{\theta,j}\overset{d}{=}
\sqrt{1-\theta}\,G'
+\sqrt{\theta}\,Z'_j,
\qquad
\theta\in\{0,0.01,0.02,0.03,0.05\}.
\end{equation}
The corresponding Lévy bases are mixed independently. The parameter $\theta$ controls the contribution of the non-Gaussian component, with $\theta=0$ corresponding to the Gaussian null hypothesis.

Three of the alternatives are compound Poisson (CP) seeds of the form
\[
Z'_j \overset{d}{=} \sum_{k=1}^{N_j} J_{j,k},
\qquad N_j \sim \mathrm{Poisson}(\lambda_j),
\]
where $\lambda_j$ denotes the jump intensity and $J_{j,k}$ are independent and identically distributed jump marks, independent of $N_j$.

To also examine non-Gaussianity arising from infinite jump activity, we include a normal-inverse Gaussian (NIG) seed with characteristic exponent
\[
\psi_j(z)=i\mu z+\delta\left(\sqrt{\alpha^2-\beta^2}-\sqrt{\alpha^2-(\beta+iz)^2}\right),
\]
where $\alpha$, $\beta$, $\delta$ and $\mu$ are the shape, asymmetry, scale and location parameters, respectively. We set $\beta=\mu=0$ to obtain a symmetric, centred seed. The parameter specifications of all four alternatives are reported in Table~\ref{tab:seeds}.

\begin{figure}[!t]
\centering
\includegraphics[width=\linewidth]{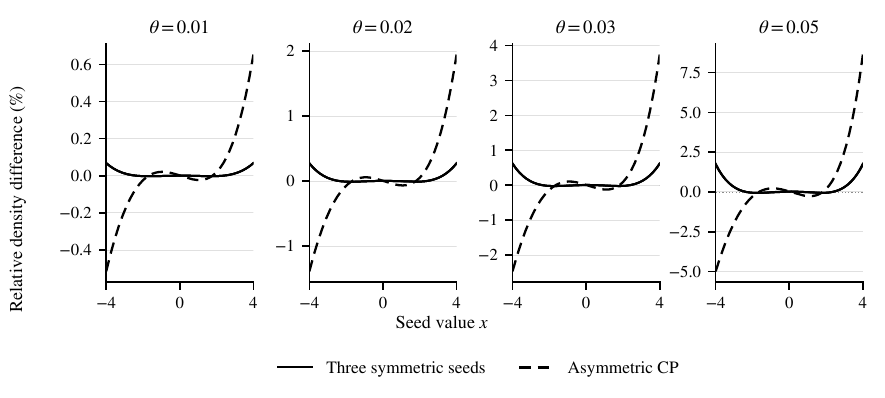}
\caption{Relative density differences, computed as $100\{q_{\theta,j}(x)/\phi(x)-1\}$, where $q_{\theta,j}$ is the density of the mixed seed $L'_{\theta,j}$ and $\phi$ is the standard Gaussian density. The three nearly coincident solid curves represent the symmetric alternatives, while the dashed curve represents the asymmetric CP alternative. The dotted zero line represents the Gaussian reference. Vertical scales differ across panels.}
\label{fig:seeds}
\end{figure}

To facilitate comparison across different jump structures, the non-Gaussian seeds are chosen to have mean zero, unit variance and fourth cumulant one. The resulting mixed seeds all have unit variance and fourth cumulant $\kappa_4=\theta^2$, while the asymmetric alternative additionally has $\kappa_3=\frac{2}{3}\theta^{3/2}$. At small $\theta$, the marginal skewness and kurtosis of the trawl levels may remain close to their Gaussian values. Figure~\ref{fig:seeds} illustrates how the densities of the mixed seeds depart from the standard Gaussian density as $\theta$ increases.

\begin{table}[!tbp]
\centering
\caption{Non-Gaussian unit-area seeds $Z'_j$. All have mean zero, variance one and fourth cumulant one.}
\label{tab:seeds}
\footnotesize
\setlength{\tabcolsep}{3pt}
\begin{tabular}{lllr}
\toprule
Seed & Activity & Seed specification & $\kappa_6(Z'_j)$ \\
\midrule
Fixed-jump CP & finite & $\lambda_j=1$, $J=\pm1$ with equal probabilities & $1$ \\
Laplace CP & finite & $\lambda_j=6$, $J=B/\sqrt{6}$, $B\sim\mathrm{Laplace}(0,1/\sqrt{2})$ & $5/2$ \\
Asymmetric CP & finite & $\lambda_j=9$, $J=(E-1)/3$, $E\sim\mathrm{Exp}(1)$ & $265/81$ \\
Symmetric NIG & infinite & $\alpha=\delta=\sqrt{3}$, $\beta=\mu=0$ & $5$ \\
\bottomrule
\end{tabular}
\end{table}

For each of the resulting process specifications, we generate $n=35,040$ increments at sampling intervals $\Delta_n\in\{1/96,1/192,1/672\}$. Taking one day as the unit of time, the coarsest sampling interval corresponds to the 15-minute sampling frequency of the electricity-load data used in Section~\ref{sec:empirical_application}, with $n=35,040$ increments spanning one year. The three sampling schemes thus correspond to observation horizons of 365, 182.5 and approximately 52.1 days, respectively. Writing $\Delta_n=n^{-\gamma}$ gives $\gamma\approx0.436$, $0.502$ and $0.622$. These sampling schemes are chosen to examine finite-sample performance for exponents below, near and above the threshold $\gamma=1/2$ associated with the asymptotic condition $n\Delta_n^2\to0$ in Theorem~\ref{CLT}.

The Gaussian component is simulated on the observation grid by circulant embedding of the implied covariance sequence and an FFT-based method, followed by variance scaling~\cite{WoodChan94}. For the finite-activity compound-Poisson alternatives, we sample Poisson event counts and their marks, including contributions already active at time zero, and weight them by the periodic kernel~\cite{ContTank15}. For NIG, jumps of magnitude at least $\varepsilon=0.00625$ are simulated explicitly while smaller jumps are replaced by an independent Gaussian component with their omitted variance, following the small-jump approximation principle in~\cite{ContTank15}.

\subsection{Testing procedures}\label{sec:testing-procedures}
For each simulated path, we calculate the statistic $T_p^n$ defined in \eqref{def_test} over the grid $p_j=2+0.02j$, $j=1,\ldots,101$. We consider both tests based on individual powers and procedures that combine information across several powers.

For a set of distinct powers $\mathbf{p}=(p_1,\ldots,p_d)$, let $\mathbf{T}_{\mathbf{p}}^n=(T_{p_1}^n,\ldots,T_{p_d}^n)^\top$ and let $\Sigma_{\mathbf{p}}$ be the limiting covariance matrix given in Theorem~\ref{CLT}. The Wald statistic is
\begin{equation}\label{eq:wald}
W{\mathbf p}^n=(\mathbf T_{\mathbf p}^n)^\top\Sigma_{\mathbf p}^{-1}\mathbf T_{\mathbf p}^n,
\end{equation}
which is compared with the $95\%$ quantile of a $\chi_d^2$ distribution. Since statistics at different powers are strongly correlated, adding powers may lead to an ill-conditioned covariance matrix. We therefore restrict attention to the power sets ${3,4}$ and ${2,3,4}$.

An alternative way of combining information across powers, without requiring inversion of the covariance matrix, is to integrate the statistics over an interval of powers. Using the previously defined grid and trapezoidal weights, we construct
\begin{equation}\label{eq:integral}
I_{[2,4]}^n =
\frac{\sum_{j=1}^{101} w_j T_{p_j}^n}
{\left\{\sum_{j,k=1}^{101} w_j w_k \Sigma_{\mathbf{p}}^{j,k}\right\}^{1/2}},
\qquad
w_j =
\begin{cases}
0.01, & j\in\{1,101\},\\
0.02, & 1<j<101.
\end{cases}
\end{equation}

We reject at the nominal $5\%$ level when $|I_{[2,4]}^n|>z_{0.975}$. Since the grid consists of a fixed number of powers, this calibration follows from the finite-dimensional Gaussian limit in Theorem~\ref{CLT}.

We compare these procedures with three benchmarks: the jump-detection test of Lee and Mykland~\cite{LeeMykland2008} (LM), the dependence-corrected Jarque--Bera test of~\cite{LobatoVelasco04} (CJB), and the Gaussianity test of Grivas, Psaradakis, and V\'avra~\cite{GrivasEtAl2026} (GPV). LM is not itself a Gaussianity test, but is relevant here because the periodic trawl processes considered are continuous under the Gaussian null, whereas jumps in the driving Lévy basis can produce discontinuities in the observed process. This connection depends on the kernel and need not hold for MMA processes generally.

CJB and GPV instead assess marginal Gaussianity through skewness and kurtosis. CJB adjusts for serial dependence through $F_3$ and $F_4$, whereas GPV uses an autoregressive-sieve bootstrap. Both operate on the observed process levels, in contrast to LM and the proposed tests, which use increments. The benchmarks' assumptions are not guaranteed for every trawl specification and sampling regime, so we examine their empirical size as well as their power.

We use $5{,}000$ Monte Carlo replications for each trawl, sampling interval and seed setting. At $\theta=0$, there is one Gaussian-null scenario per trawl and interval; for $\theta>0$, mean power is averaged equally over the four non-Gaussian seeds unless stated otherwise. The proposed tests, LM and CJB use all $5{,}000$ replications. The more computationally intensive GPV comparison uses the first $1{,}000$ matched replications, with uncapped Yule--Walker AR estimates, a residual-based innovation scale, $399$ outer bootstrap replications and $100$ inner bootstrap replications.

\subsection{Simulation results}\label{sec:results}
We first examine the empirical size of the testing procedures reported in Table~\ref{tab:main}. Under the Gaussian null hypothesis, the rejection rates of the proposed tests range from $4.02\%$ to $5.32\%$ across the two dependence specifications and three sampling intervals. In particular, the empirical rejection rates remain close to the nominal 5\% significance level at the coarsest sampling interval, despite its correspondence to a sampling exponent $\gamma\approx0.436$ below the threshold associated with the condition $n\Delta_n^2\to0$ in Theorem~\ref{CLT}. The individual test based on $T_4^n$ tends to be conservative, whereas the remaining proposed procedures generally exhibit rejection rates closer to the nominal significance level.

\begin{sidewaystable}[p]
\centering
\caption{Full-sample empirical rejection rates (percent) for the proposed Gaussianity procedures and external benchmarks under short- and long-memory periodic trawls.}
\label{tab:main}
\scriptsize
\setlength{\tabcolsep}{2.7pt}
\renewcommand{\arraystretch}{1.12}
\begin{tabular}{@{}ll*{8}{r}@{\hspace{8pt}}*{8}{r}@{}}
\toprule
& & \multicolumn{8}{c}{Exponential (short memory)} & \multicolumn{8}{c}{supGamma (long memory)} \\
\cmidrule(lr){3-10}\cmidrule(l){11-18}
$\Delta_n$ & $\theta$ & $T_3^n$ & $T_4^n$ & $W_1$ & $W_2$ & $I_{2,4}$ & LM & CJB & GPV & $T_3^n$ & $T_4^n$ & $W_1$ & $W_2$ & $I_{2,4}$ & LM & CJB & GPV \\
\midrule
$1/96$ & $0$ & 5.12 & 4.02 & 4.74 & 4.60 & 4.82 & 3.56 & 2.52 & 9.30 & 4.80 & 4.12 & 4.64 & 4.68 & 4.66 & 4.64 & 2.50 & 4.30 \\
 & $0.01$ & 17.92 & 19.56 & \textbf{19.58} & 19.35 & 19.18 & 17.52 & 2.58 & 9.80 & 6.25 & 6.00 & \textbf{6.26} & 6.24 & \textbf{6.26} & 5.98 & 2.66 & 5.00 \\
 & $0.02$ & 76.06 & 76.97 & 75.68 & 73.85 & \textbf{77.54} & 60.14 & 2.71 & 10.28 & 17.14 & 16.52 & 17.06 & 16.02 & \textbf{17.40} & 12.77 & 2.67 & 4.60 \\
 & $0.03$ & 98.26 & 98.35 & 98.17 & 97.90 & \textbf{98.47} & 90.69 & 2.73 & 10.48 & \textbf{48.39} & 44.40 & 45.94 & 43.14 & 47.71 & 28.42 & 2.49 & 5.03 \\
 & $0.05$ & \textbf{100.00} & \textbf{100.00} & \textbf{100.00} & \textbf{100.00} & \textbf{100.00} & 99.90 & 2.68 & 9.72 & \textbf{97.97} & 95.82 & 97.34 & 96.60 & 97.46 & 68.00 & 2.74 & 5.47 \\
\addlinespace[.25em]
$1/192$ & $0$ & 4.90 & 4.30 & 4.52 & 5.32 & 4.76 & 4.68 & 2.28 & 5.90 & 4.74 & 4.20 & 4.32 & 5.18 & 4.82 & 4.68 & 2.90 & 3.40 \\
 & $0.01$ & 49.20 & \textbf{52.53} & 51.08 & 49.80 & 51.84 & 44.41 & 2.16 & 6.05 & 9.37 & 9.63 & \textbf{10.10} & 9.99 & 9.73 & 8.82 & 2.50 & 1.95 \\
 & $0.02$ & 97.50 & \textbf{97.84} & 97.53 & 97.21 & \textbf{97.84} & 93.92 & 2.34 & 5.97 & 44.28 & 43.00 & 42.30 & 40.23 & \textbf{44.52} & 30.48 & 2.41 & 2.85 \\
 & $0.03$ & 99.90 & 99.92 & 99.90 & 99.89 & \textbf{99.93} & 99.61 & 2.30 & 5.42 & \textbf{89.33} & 86.46 & 87.55 & 85.61 & 88.86 & 60.70 & 2.54 & 2.83 \\
 & $0.05$ & \textbf{100.00} & \textbf{100.00} & \textbf{100.00} & \textbf{100.00} & \textbf{100.00} & \textbf{100.00} & 2.32 & 6.25 & \textbf{99.98} & 99.96 & \textbf{99.98} & 99.96 & 99.96 & 95.09 & 2.62 & 2.58 \\
\addlinespace[.25em]
$1/672$ & $0$ & 4.78 & 4.42 & 4.58 & 4.94 & 4.46 & 4.60 & 1.82 & 2.70 & 5.32 & 4.44 & 4.88 & 5.10 & 4.82 & 4.58 & 2.24 & 3.10 \\
 & $0.01$ & 91.80 & \textbf{93.36} & 92.95 & 92.70 & 92.90 & 91.27 & 1.98 & 3.08 & 41.55 & 43.15 & 42.33 & 40.43 & \textbf{43.24} & 34.93 & 2.22 & 3.53 \\
 & $0.02$ & 99.84 & \textbf{99.88} & 99.86 & 99.82 & 99.87 & 99.64 & 1.82 & 2.80 & 96.10 & 96.28 & 95.87 & 95.26 & \textbf{96.41} & 87.11 & 2.02 & 3.35 \\
 & $0.03$ & \textbf{100.00} & \textbf{100.00} & \textbf{100.00} & \textbf{100.00} & \textbf{100.00} & 99.99 & 1.75 & 2.95 & 99.89 & \textbf{99.92} & 99.87 & 99.83 & 99.91 & 99.02 & 2.11 & 2.85 \\
 & $0.05$ & \textbf{100.00} & \textbf{100.00} & \textbf{100.00} & \textbf{100.00} & \textbf{100.00} & \textbf{100.00} & 1.96 & 2.85 & \textbf{100.00} & \textbf{100.00} & \textbf{100.00} & \textbf{100.00} & \textbf{100.00} & \textbf{100.00} & 2.14 & 2.97 \\
\bottomrule
\end{tabular}
\par\smallskip
\begin{minipage}{\linewidth}\scriptsize
\emph{Note.} $W_1=W_{\{3,4\}}^n$, $W_2=W_{\{2,3,4\}}^n$, and $I_{2,4}=I_{[2,4]}^n$. Entries at $\theta=0$ are empirical rejection frequencies under the Gaussian null; for $\theta>0$ entries are equally weighted averages over the four non-Gaussian seed families. All tests use $n=35{,}040$; the proposed tests, LM and CJB use $5{,}000$ replications per scenario, whereas GPV uses the first $1{,}000$ matched replications. GPV uses uncapped Yule--Walker AR coefficient estimates and a residual-based innovation scale. LM and the proposed procedures use increments; CJB and GPV use process levels. Bold entries indicate the highest mean power within each dependence specification and non-Gaussian configuration (ties are retained). Nominal significance level: $5\%$.
\end{minipage}
\end{sidewaystable}

\begin{figure}[p]
\centering
\includegraphics[width=\linewidth]{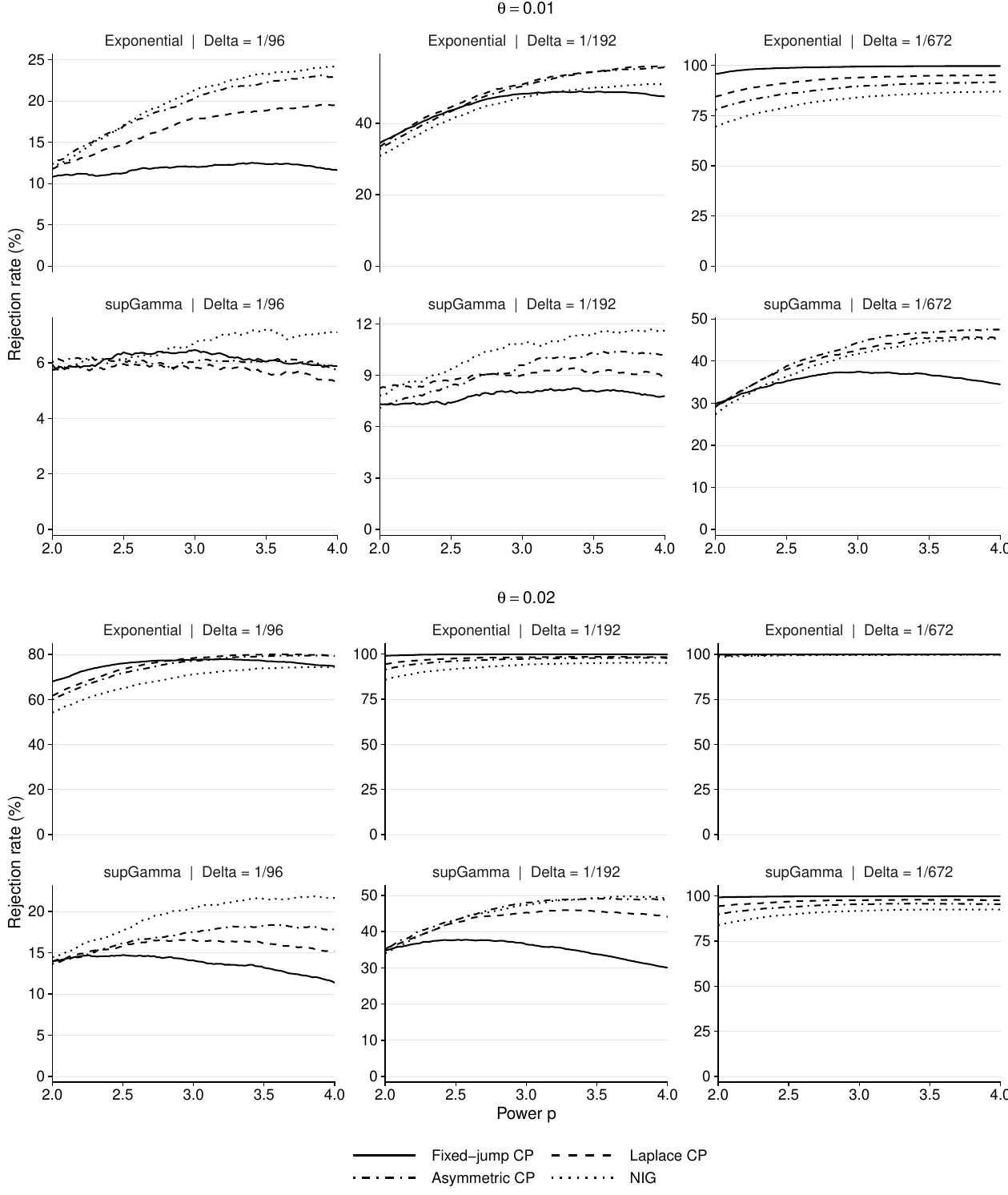}
\caption{Seed-specific empirical rejection rates (percent) of $T_p^n$ for $\theta=0.01$ (upper block) and $\theta=0.02$ (lower block), over $p\in[2,4]$. Within each block, the upper row shows the exponential trawl and the lower row the supGamma trawl, with sampling intervals $\Delta_n=1/96$, $1/192$ and $1/672$ from left to right. The four line types represent the fixed-jump compound Poisson, Laplace compound Poisson, asymmetric compound Poisson and NIG alternatives. Each curve is based on $5{,}000$ Monte Carlo replications with $n=35{,}040$ and a nominal significance level of $5\%$.}
\label{fig:singleton}
\end{figure}

Turning to power, Figure~\ref{fig:singleton} presents seed-specific empirical rejection rates of the individual tests based on $T_p^n$ for $\theta=0.01$ and $\theta=0.02$ over $p\in[2,4]$. Despite the common variance and fourth cumulant of the alternative seeds, their power profiles differ. In particular, power against the fixed-jump compound Poisson alternative often decreases at larger values of $p$, whereas the NIG alternative generally favours larger powers. These differences suggest that the relative performance of the individual tests depends on distributional properties beyond the fourth cumulant and that no single choice of $p$ is uniformly preferable across the alternatives considered.

Across the proposed procedures, power generally increases as the sampling interval decreases, despite the corresponding reduction in the observation horizon. At the coarser sampling intervals, power is substantially higher under the exponential specification than under the supGamma specification. For instance, at $\theta=0.02$, the mean power of the integrated test increases from $77.54\%$ to $99.87\%$ for the exponential trawl and from $17.40\%$ to $96.41\%$ for the supGamma trawl as $\Delta_n$ decreases from $1/96$ to $1/672$. The difference in power between the two dependence specifications thus becomes considerably smaller at the finest sampling interval for this value of $\theta$.

Given the sensitivity of the individual tests to the choice of power, it is of particular interest to examine whether combining several powers provides more consistent performance. The integrated statistic $I_{2,4}$ performs well in this regard, with mean power never more than $0.69$ percentage points below the best-performing proposed test in any of the reported non-Gaussian configurations. The Wald combinations, by contrast, offer no systematic improvement over the individual tests. Moreover, adding a third coordinate increases the condition number of the Gaussian covariance matrix from approximately $25$ to $200$, illustrating the numerical difficulties associated with combining strongly correlated statistics.

Among the external benchmarks, LM performs competitively but generally exhibits lower power against weaker alternatives. Its power also depends on the memory of the process, with substantially lower rejection rates under the long-memory specification, particularly at the coarser sampling intervals. CJB and GPV, by contrast, show little sensitivity to increasing $\theta$. This is consistent with the construction of the alternatives in \eqref{eq:seedmix}, for which departures from marginal Gaussianity may remain small. The benchmarks also differ in their finite-sample calibration: CJB is consistently conservative, whereas the empirical size of GPV varies considerably across sampling configurations. The power comparisons should therefore be interpreted in light of both the different testing objectives and the differences in empirical size.

Taken together, the simulation results suggest that $I_{2,4}$ provides a useful default among the proposed procedures when the form of the non-Gaussian alternative is unknown. It achieves competitive average power across the configurations considered while avoiding both the selection of a particular power and the inversion of a potentially ill-conditioned covariance matrix.

\section{Empirical application}\label{sec:empirical_application}

We illustrate the proposed Gaussianity tests using electricity-load data from the Germany--Luxembourg (DE--LU) bidding zone, available through the ENTSO-E Transparency Platform. The sample contains $105{,}216$ observations at 15-minute intervals from 1 January 2023 to 31 December 2025. To remove systematic seasonal variation, we estimate a seasonal component by ordinary least squares, incorporating a linear trend, four annual and three weekly Fourier harmonics, and four intraday harmonics with coefficients varying across weekdays, Saturdays, and Sundays or German public holidays. Subtracting the estimated seasonal component $\widehat{\Lambda}(t)$ from the observed load $L_t$ yields the deseasonalized series $X_t=L_t-\widehat{\Lambda}(t)$. The resulting series is divided into twelve calendar quarters while retaining the original sampling frequency.

\begin{figure}[!htbp]
\centering
\includegraphics[width=0.94\linewidth]{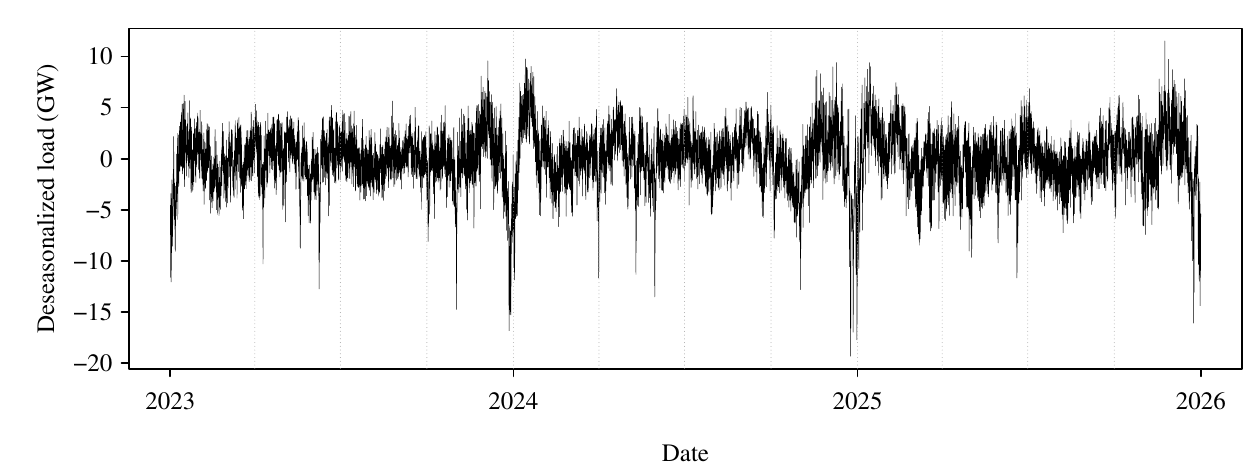}
\caption{Deseasonalized electricity load in the Germany--Luxembourg bidding zone, 2023--2025 (GW). Dotted vertical lines mark calendar-quarter boundaries.}
\label{fig:empirical_full_series_quarters}
\end{figure}

\begin{figure}[!htbp]
\centering
\includegraphics[width=\linewidth]{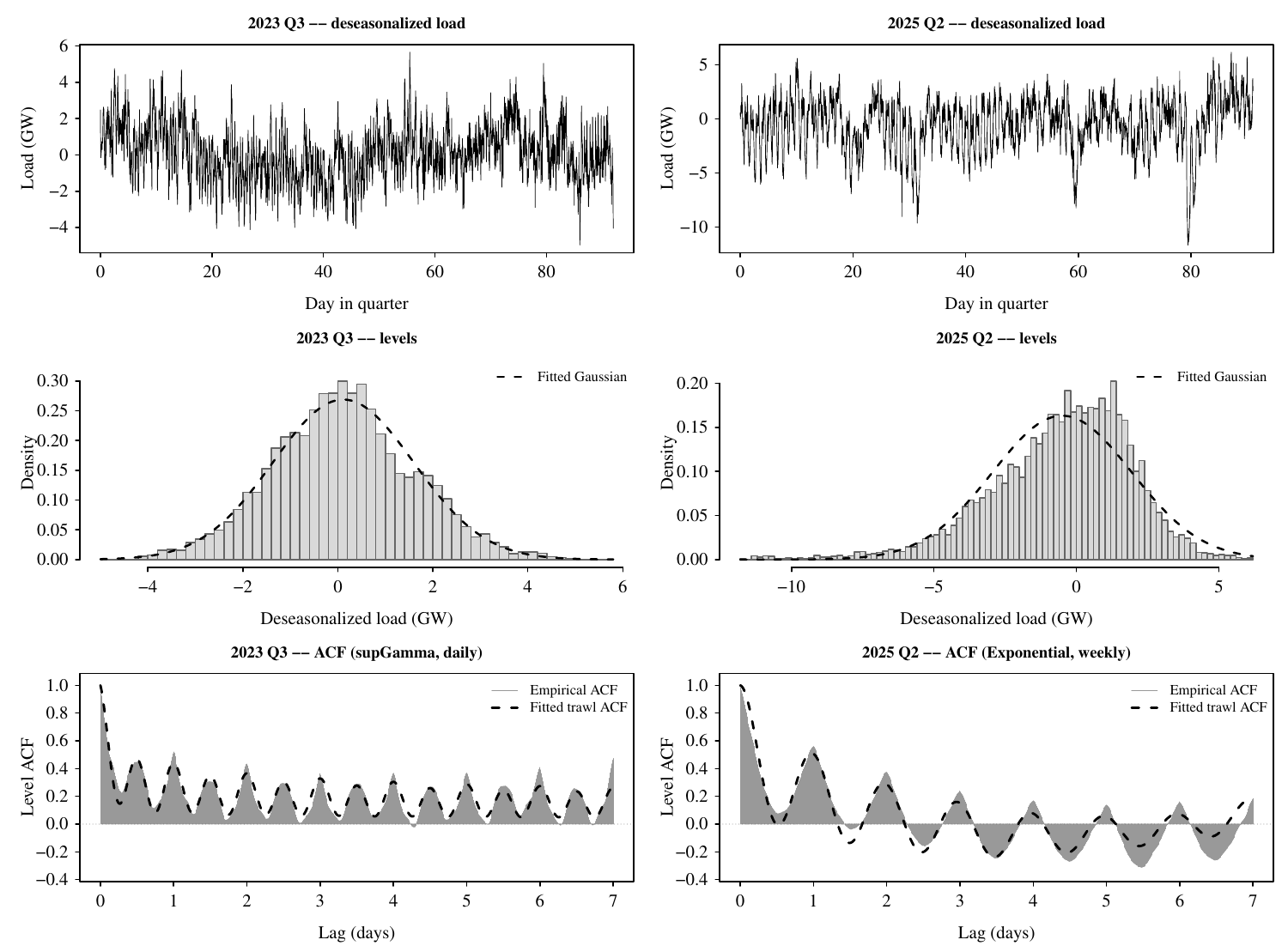}
\caption{Exploratory diagnostics for 2023 Q3 (left) and 2025 Q2 (right). Top: deseasonalized electricity load (GW). Middle: histograms of the observed process levels with fitted Gaussian densities (black dashed), using the empirical mean and variance. Bottom: empirical autocorrelation functions (grey) and fitted periodic trawl autocorrelations (black dashed).}
\label{fig:empirical_quarterly_diagnostics}
\end{figure}

To examine the distributional and dependence characteristics of the series more closely, we consider 2023 third quarter (Q3) and 2025 second quarter (Q2), which have the smallest and largest standard deviations of 15-minute increments, respectively. Figure~\ref{fig:empirical_quarterly_diagnostics} presents the deseasonalized series, their marginal distributions and autocorrelation functions for these two quarters.

The marginal distributions are compared with Gaussian densities fitted using the empirical mean and variance of each quarter. While the distribution for 2023 Q3 appears approximately Gaussian, 2025 Q2 exhibits a more pronounced left tail. The empirical autocorrelations also reveal distinct periodic dependence patterns. To investigate these, we fit the weighted periodic trawl covariance model of \citet{Veraart24} using unweighted nonlinear least squares over selected lags spanning seven days. For 2023 Q3, a daily supGamma specification with two Fourier harmonics captures the recurring daily oscillations, while a weekly exponential specification with seven harmonics captures the dependence pattern in 2025 Q2. The corresponding seven-day autocorrelation RMSEs are $0.045$ and $0.077$, respectively, suggesting that periodic trawl models provide a plausible description of the observed dependence structure.

For the Gaussianity analysis, we calculate power variations using successive 15-minute increments within each quarter, excluding increments across quarter boundaries. Table~\ref{tab:empirical_moment_ratios} reports the ratios $U_3^n$ and $U_4^n$ underlying the individual statistics $T_3^n$ and $T_4^n$. Under the Gaussian null, these ratios converge to $\mathfrak m_6/\mathfrak m_3^2=5.89$ and $\mathfrak m_8/\mathfrak m_4^2=11.67$, respectively. The table shows how far the observed ratios lie from these reference values and how they vary between quarters.

\begin{table}[!htbp]
\centering
\caption{Empirical power-variation ratios for the deseasonalized series, computed separately within each calendar quarter. The reference values in the last row are theoretical limits under Gaussianity, not critical values.}
\label{tab:empirical_moment_ratios}
\begin{tabular}{lrr}
\toprule
Quarter & $U_3^n$ & $U_4^n$ \\
\midrule
2023 Q1 & 125.69 & 385.10 \\
2023 Q2 & 298.04 & 662.18 \\
2023 Q3 & 186.23 & 486.62 \\
2023 Q4 & 106.43 & 285.66 \\
2024 Q1 & 138.01 & 390.95 \\
2024 Q2 & 145.11 & 375.90 \\
2024 Q3 & 246.26 & 757.53 \\
2024 Q4 & 177.67 & 449.13 \\
2025 Q1 & 122.51 & 367.98 \\
2025 Q2 & 124.90 & 339.78 \\
2025 Q3 & 130.04 & 335.84 \\
2025 Q4 & 146.83 & 389.28 \\
\midrule
Gaussian reference & 5.89 & 11.67 \\
\bottomrule
\end{tabular}
\end{table}

The ratios exceed their Gaussian reference values in every quarter: $U_3^n$ ranges from $106.43$ to $298.04$, and $U_4^n$ from $285.66$ to $757.53$. These large values reflect the sensitivity of higher-order power variations to extreme increments. In a descriptive check, the largest $1\%$ of absolute increments within each quarter contribute at least $99\%$ of the sixth-order and $99.9\%$ of the eighth-order variation. Some of the largest changes also coincide with abrupt transitions in the supplied seasonal component.

We apply the individual tests $T_3^n$ and $T_4^n$, the Wald tests $W_{\{3,4\}}^n$ and $W_{\{2,3,4\}}^n$, and the integrated test $I_{[2,4]}^n$. All five reject Gaussianity at the nominal $5\%$ level in each of the twelve quarters, with computed $p$-values below $10^{-300}$ throughout. The results thus indicate substantial departures from the Gaussian reference, including in quarters where the marginal distribution appears approximately Gaussian.

\section{Conclusion}\label{sec:conclusion}

In this paper, we have developed high-frequency power-variation tests for Gaussianity in a class of L\'evy-driven mixed moving average processes. The tests exploit the different asymptotic behaviour of power-variation ratios under Gaussian and non-Gaussian driving L\'evy bases. We establish their asymptotic distributions under the Gaussian null, providing the theoretical foundation for individual tests and procedures combining multiple powers.

The simulation study shows that the proposed tests maintain rejection rates close to the nominal significance level and gain power as the sampling interval decreases, under both short- and long-memory dependence. The performance of individual statistics depends on the underlying jump distribution, motivating the combination of several powers. In particular, the integrated statistic $I_{[2,4]}^n$ achieves consistently competitive average power without requiring the selection of a particular power or the inversion of a potentially ill-conditioned covariance matrix. It therefore provides a practical default among the procedures considered. The proposed tests also generally outperform the benchmark procedures against the weak non-Gaussian alternatives examined in the simulations, although these comparisons must be interpreted in light of their different testing objectives and empirical sizes.

Finally, the application to deseasonalized electricity-load data illustrates the use of the proposed tests in the presence of pronounced periodic dependence. All five tests reject the Gaussian null across the twelve quarters, with power-variation ratios substantially exceeding their Gaussian reference values. Together, the theoretical, simulation and empirical results demonstrate the potential of high-frequency power variations for assessing Gaussianity in dependent processes.

\section{Proofs}

In what follows, $C>0$ stands for a generic non-random constant independent
of $n$, whose value may change from line to line. We also employ
the notation $x\lesssim y$ to indicate that $x\leq Cy$.

Note that, by stationarity, 
\[
\Delta^{n}_{i}X=\Delta^{n}_{i}\tilde{X},
\]
where $\tilde{X}$ is defined as in \eqref{model_mma} but $L$ is
replaced by

\[
\tilde{L}(A):=L(A)-\mathbb{E}[L(A)].
\]
Therefore, without loss of generality, we may and do assume that $L$
is centred. Furthemore, by the Lévy-Itô decomposition of Lévy bases
(see \cite{Ped03}), we may further decompose 
\begin{equation}
X_{t}=X^{c}_{t}+X^{J}_{t},\label{eq:Levy_Ito_X}
\end{equation}
where 
\begin{equation}
\begin{aligned}X^{c}_{t}:= & \sigma\int_{A_{t}}f(t-s,x)W(\mathrm{d}s,\mathrm{d}x);\\
X^{J}_{t}:= & \int_{A_{t}}\int_{\mathbb{R}}yf(t-s,x)(N-\mu)(\mathrm{d}y,\mathrm{d}s,\mathrm{d}x),
\end{aligned}
\label{eq:def_Xc-XJ}
\end{equation}
where $W$ is a purely Gaussian Lévy bases and $N$ is a Poisson random
measure with intensity $\mu(\mathrm{d}y,\mathrm{d}s,\mathrm{d}x)=\nu(\mathrm{d}y)\mathrm{d}s\mathrm{d}x$.
We prepare two lemmas. The first one deals with limit of $F$-moments of sequence of infinitely divisible random variables and it may be of general interest. We would like to emphasize that our arguments are mainly based on the techniques introduced in \cite{FigueroaLop08}.

\begin{lemma}\label{lem:id-array} Let $(r_{n})_{n\geq1}$ be a sequence
of positive numbers such that $r_{n}\to0$, and let $(\xi_{n})_{n\geq1}$
be a sequence of centered infinitely divisible random variables without
Gaussian component and characteristic triplets $(\gamma_{n},0,\nu_{n})$.
Let $F$ be twice continuously differentiable such that $F(0)=F^{\prime}(0)=0$.
Suppose that there exists a twice continuously differentiable submultiplicative
function $G$, with $G\geq1$ and $\lvert G^{\prime}\rvert+\lvert G^{\prime\prime}\rvert\lesssim G$,
such that 
\begin{equation}
\lvert F(x)\rvert+\lvert F^{\prime}(x)\rvert+\lvert F^{\prime\prime}(x)\rvert\leq G(x),\,\,\,x\in\mathbb{R}.\label{eq:domination}
\end{equation}
Assume that 
\begin{equation}
\sup_{n\geq1}\frac{1}{r_{n}}\int_{\mathbb{R}}(\lvert x\rvert\wedge\lvert x\rvert^{2})\nu_{n}(\mathrm{d}x)<\infty,\label{eq:char-bound}
\end{equation}
as well as 
\begin{equation}
\lim_{m\to\infty}\sup_{n\geq1}\frac{1}{r_{n}}\int_{\lvert x\rvert>m}G(x)\nu_{n}(\mathrm{d}x)=0.\label{eq:UI}
\end{equation}
Then, as $n\to\infty$ 
\begin{equation}
\frac{1}{r_{n}}\rvert\mathbb{E}[F(\xi_{n})]-\int_{\mathbb{R}}F(x)\nu_{n}(\mathrm{d}x)\rvert\to0.\label{eq:main-comparison}
\end{equation}
\end{lemma}

\begin{proof}Trough the proof, if $f$ is a function that is twice
continuously differentiable, we write
\[
\mathcal{A}_{n}f(y):=\int_{\mathbb{R}}D_{f}(y,x)\nu_{n}(\mathrm{d}x),
\]
where $D_{f}(y,x):=f(y+x)-f(y)-f^{\prime}(y)x$. Note first that by
\eqref{eq:domination} -- \eqref{eq:UI}, we have
\begin{equation}
\lvert\mathcal{A}_{n}F\rvert\leq Cr_{n}G,\,\,\,y\in\mathbb{R},n\geq1.\label{eq:gen-bound}
\end{equation}
By assumption, the same estimate is valid for $\mathcal{A}_{n}G$. Now, let $L^{n}$ be a Lévy process such that $L^{n}_{1}\overset{d}{=}\xi_{n}$.
Since $\xi_{n}$ is centered, the Lévy-Itô decomposition implies that
$L^{n}_{t}=\int^{t}_{0}\int_{\mathbb{R}}x(N^{n}-\mu^{n})(\mathrm{d}s,\mathrm{d}x)$,
where $N^{n}$ is a Poisson random measure with intensity $\mu^{n}(\mathrm{d}s,\mathrm{d}x)=\mathrm{d}s\nu_{n}(\mathrm{d}x)$.
Note that by \eqref{eq:UI} and Theorem 3 in \cite{BerKunhSchi22}
\begin{equation}
\mathbb{E}[\sup_{t\leq1}G(L^{n}_{t})]<\infty.\label{eq:moment}
\end{equation}
This along with Itô's formula and \eqref{eq:gen-bound}, let us conclude
that Dynkin's formula holds, i.e. 
\[
\mathbb{E}[F(L^{n}_{t})]=\mathbb{E}\left(\int^{t}_{0}\mathcal{A}_{n}F(L^{n}_{s})\mathrm{d}s\right),\,\,t\geq0.
\]
 In view that $F(0)=F'(0)=0$, we also have that $\mathcal{A}_{n}F(0)=\int_{\mathbb{R}}F(x)\nu_{n}(\mathrm{d}x).$
Therefore, by letting $\Phi_{n}(y):=r^{-1}_{n}\lvert\mathcal{A}_{n}F(y)-\mathcal{A}_{n}F(0)\rvert$,
it is enough to show that 
\begin{equation}
\sup_{t\leq1}\mathbb{E}[\Phi_{n}(L^{n}_{t})]\to0,\,\,\text{as }n\to\infty.\label{eq:reduction_dynkins}
\end{equation}
To do so we control the expectation $\mathbb{E}[\Phi_{n}(L^{n}_{t})]$
for small and large values of $L^{n}_{t}$. Fix $m\in\mathbb{N}$
and $0<\eta\leq1$. For $\lvert y\rvert\leq\eta$, Taylor's formula
and the continuity of $F$, $F'$ and $F''$ give 
\[
\lvert D_{F}(y,x)-D_{F}(0,x)\rvert\lesssim\theta_{m}(\eta)(\lvert x\rvert\wedge\lvert x\rvert^{2})+G(x)\mathbf{1}_{\lvert x\rvert>m},\,\,\,\,x\in\mathbb{R},
\]
where $\theta_{m}(\eta)\to0$ as $\eta\downarrow0$ for every fixed
$m$. By assumption, we also have $\Phi_{n}(y)\lesssim G(y)$. Thus,
\begin{equation}
\mathbb{E}[\Phi_{n}(L^{n}_{s})]\lesssim\theta_{m}(\eta)+\sup_{n\geq1}\frac{1}{r_{n}}\int_{\lvert x\rvert>m}G(x)\nu_{n}(\mathrm{d}x)+\mathbb{E}\big[G(L^{n}_{t})\mathbf{1}_{\lvert L^{n}_{t}\rvert\geq\eta}\big],\label{eq:secondtolast_ineq}
\end{equation}
where we further used \eqref{eq:char-bound}. To conclude the proof
we are left to verify that for all $0<\eta\leq1$ 
\begin{equation}
\sup_{t\leq1}\mathbb{E}\big[G(L^{n}_{t})\mathbf{1}_{\lvert L^{n}_{t}\rvert\geq\eta}\big]\lesssim\eta^{-2}r_{n}.\label{eq:tail}
\end{equation}
If this were true, \eqref{eq:reduction_dynkins} would be obtained
by letting first $\eta\downarrow0$ and then $m\to\infty$ in \eqref{eq:secondtolast_ineq}.
In order to obtain \eqref{eq:tail}, fix $\chi$ a twice continuously
differentiable function satiwsfying that $0\leq\chi\leq1$, $\chi=0$
on $[-\frac{1}{2},\frac{1}{2}]$ and $\chi=1$ on $\mathbb{R}\backslash(-1,1)$,
and set $h_{\eta}(y):=G(y)\chi(y/\eta)$. Then, $h_{\eta}$ satisfies
the same assumptions as $F$ so that Dynkin's formula applies to $h_{\eta}$.
Using this, the fact that $G(y)\mathbf{1}_{\lvert y\rvert\geq\eta}\leq h_{\eta}(y)$,
and \eqref{eq:gen-bound} with $h_{\eta}$ instead of $F$, we deduce
that 
\[
\mathbb{E}\big[G(L^{n}_{t})\mathbf{1}_{\lvert L^{n}_{t}\rvert\geq\eta}\big]\leq\mathbb{E}[h_{\eta}(L^{n}_{t})]=\int^{t}_{0}\mathbb{E}[\mathcal{A}_{n}h_{\eta}(L^{n}_{s})]\mathrm{d}s\lesssim\eta^{-2}r_{n}\sup_{s\leq1}\mathbb{E}[G(L^{n}_{s})]\lesssim\eta^{-2}r_{n},
\]
as required.\end{proof}

The following lemma involves some moment estimates associated to the
increments of $X$.
\begin{lemma}\label{estimates_incX} For $i=1,\ldots$, let 
\begin{equation}
\begin{aligned}\varrho^{n}_{i}:= & \int_{A_{i\Delta_{n}}\backslash A_{(i-1)\Delta_{n}}}f(i\Delta_{n}-s,x)L(\mathrm{d}s,\mathrm{d}x);\\
\chi^{n}_{i}:= & \int_{A_{(i-1)\Delta_{n}}\backslash A_{i\Delta_{n}}}f((i-1)\Delta_{n}-s,x)L(\mathrm{d}s,\mathrm{d}x);\\
\alpha^{n}_{i}:= & \int_{A_{i\Delta_{n}}\cap A_{(i-1)\Delta_{n}}}[f(i\Delta_{n}-s,x)-f((i-1)\Delta_{n}-s,x)]L(\mathrm{d}s,\mathrm{d}x),
\end{aligned}
\label{eq:def_triang_array_incX}
\end{equation}
and suppose that the assumptions of Theorem \ref{LLNVp} are satisfied.
Then, for any $2\leq q\leq p+\varepsilon$, 
\begin{equation}
\mathbb{E}(\rvert\alpha^{n}_{i}\rvert^{q})\leq C\Delta^{q}_{n};\,\,\mathbb{E}(\rvert\varrho^{n}_{i}\rvert^{q})\leq C\Delta_{n};\,\,\mathbb{E}(\rvert\chi^{n}_{i}\rvert^{q})\leq C\Delta_{n}.\label{eq:moment_est}
\end{equation}
If in addition $L$ is purely Gaussian, we further have that for any
$q>0$
\begin{equation}
\mathbb{E}(\rvert\varrho^{n}_{i}\rvert^{q})\leq C\Delta^{q/2}_{n};\,\,\mathbb{E}(\rvert\chi^{n}_{i}\rvert^{q})\leq C\Delta^{q/2}_{n}.\label{eq:moment_est_Gaussian}
\end{equation}

\end{lemma}

\begin{proof}First note that in view that $a$ is Lebesgue integrable
and $\rvert a\rvert(\mathbb{R}^{+})=a(0)$, then \hyperref[as:kernel]{Assumption ${\bf{K}}_q$}
holds for all $2\leq q\leq p+\varepsilon.$ Similarly $\ensuremath{\int_{\rvert u\rvert>1}\rvert u\rvert^{q}\nu(\mathrm{d}u)<\infty}$,
$\forall$ $2\leq q\leq p+\varepsilon.$ In particular, 
\begin{equation}
\begin{aligned}\int_{A_{i\Delta_{n}}\cap A_{(i-1)\Delta_{n}}}\rvert f(i\Delta_{n}-s,x)-f((i-1)\Delta_{n}-s,x)\rvert^{q}\mathrm{d}x\mathrm{d}s\leq & C\Delta^{q}_{n};\\
\int_{A_{i\Delta_{n}}\backslash A_{(i-1)\Delta_{n}}}\rvert f(i\Delta_{n}-s,x)\rvert^{q}\mathrm{d}x\mathrm{d}s\leq & C\Delta_{n};\\
\int_{A_{(i-1)\Delta_{n}}\backslash A_{i\Delta_{n}}}\rvert f((i-1)\Delta_{n}-s,x)\rvert^{q}\mathrm{d}x\mathrm{d}s\leq & C\Delta_{n},
\end{aligned}
\label{eq:estimate_inf}
\end{equation}
uniformly on $i$. Indeed, the first two inequalities follow, respectively,
by the the last part of \hyperref[as:kernel]{Assumption ${\bf{K}}_q$}
and the fact that $f$ is locally bounded. The last inequality can
be obtained by first noting that for all $s,u\geq0$
\begin{equation}
\rvert f(s,a(u))\rvert\lesssim\rvert f(u,a(u))\rvert+\rvert(u-s) g(s,a(u))\rvert.\label{eq:mainestimate_f}
\end{equation}
Using this and making a change of variables we deduce that
\begin{align*}
\int_{A_{(i-1)\Delta_{n}}\backslash A_{i\Delta_{n}}}\rvert f((i-1)\Delta_{n}-s,x)\rvert^{q}\mathrm{d}x\mathrm{d}s=&\int^{\infty}_{0}\int^{s+\Delta_{n}}_{s}\rvert f(s,a(u))\rvert^{q}\rvert a\rvert(\mathrm{d}u)\mathrm{d}s\\\lesssim&\int^{\infty}_{0}\int^{u}_{(u-\Delta_{n})^{+}}\rvert(u-s)g(s,a(u))\rvert^{q}\mathrm{d}s\rvert a\rvert(\mathrm{d}u)\\&+\Delta_{n}\\\lesssim&\Delta_{n}+\Delta^{q}_{n},
\end{align*}
where in the second and last inequality we used once again \hyperref[as:kernel]{Assumption ${\bf{K}}_q$}.
We conclude from this discussion that $\alpha^{n}_{i},\varrho^{n}_{i}$
and $\chi^{n}_{i}$ have finite $q-$moments. Moreover, by \citet{MarinRocker14},
we further deduce that
\begin{align*}
\mathbb{E}(\rvert\alpha^{n}_{i}\rvert^{q})\lesssim & \int_{A_{\Delta_{n}}\cap A}\rvert f(s+\Delta_{n},x)-f(s,x)\rvert^{q}\mathrm{d}x\mathrm{d}s\\
 & +\left(\int_{A_{\Delta_{n}}\cap A}\rvert f(s+\Delta_{n},x)-f(s,x)\rvert^{2}\mathrm{d}x\mathrm{d}s\right)^{q/2}\\
\lesssim & \Delta^{q}_{n}.
\end{align*}
An analogous argument shows the validity of \eqref{eq:moment_est}.
If in addition $L$ is purely Gaussian, we have that 
\[
\mathbb{E}(\rvert\varrho^{n}_{i}\rvert^{q})\lesssim\left(\int_{A_{i\Delta_{n}}\backslash A_{(i-1)\Delta_{n}}}\rvert f(i\Delta_{n}-s,x)\rvert^{q}\mathrm{d}x\mathrm{d}s\right)^{q/2}\lesssim\Delta^{q/2}_{n}.
\]
The second inequality in \eqref{eq:moment_est_Gaussian} is obtained
in the same way.\end{proof}

The following definitions will be useful later. For $i,j=0,1,\ldots$
and $j\geq i$ set 
\begin{equation}
\mathcal{P}^{n}_{A}(i,j):=\{(s,x):a(t_{j+1}-s)<x\leq a(t_{j}-s),t_{i-1}<s\leq t_{i}\},\label{Pijsetdef}
\end{equation}
where $t_{i}=i\Delta_{n}$ with the convention that $t_{-1}=-\infty$. Note that for all $k=0,1,\ldots,$ 
\begin{equation}
\mathrm{Leb}(A_{k\Delta_n}\backslash\bigcup^{k}_{i=0}\bigcup_{j\geq k}\mathcal{P}^{n}_{A}(i,j))=0.\label{eq:reprA}
\end{equation}
Using these sets, we introduce the filtrations: 
\begin{equation}
\mathscr{F}^{n}_{k}:=\sigma\left(\{L(B\cap\mathcal{P}^{n}_{A}(m,j))\lvert B\in\mathcal{B}_b(\mathbb{R}^2)\}_{j\geq m}:m=0,\ldots,k\right),\,\,\,\,k\geq0,\label{filtrationovertime}
\end{equation}
and 
\begin{equation}
\mathscr{G}^{n}_{j}:=\sigma\left(\{L(B\cap\mathcal{P}^{n}_{A}(i,m))\lvert B\in\mathcal{B}_b(\mathbb{R}^2)\}_{0\leq i\leq m}:m=0,\ldots,j\right),\,\,\,j\geq0.\label{filtrationoverspace}
\end{equation}

\begin{proof}[Proof of Theorem \ref{LLNVp}:] As usual, it is enough
to show that the convergence holds point-wise in time. Observe that, by
definition, 
\[
\Delta^{n}_{i}X=\varrho^{n}_{i}-\chi^{n}_{i}+\alpha^{n}_{i},
\]
with $\alpha^{n}_{i},\varrho^{n}_{i}$, and $\chi^{n}_{i}$ as in \eqref{eq:def_triang_array_incX}.
Lemma \ref{estimates_incX} along with the Minkowski inequality implies
that
\[
\frac{1}{\Delta_{n}}V^{n}_{p}(t)=\frac{1}{n\Delta_{n}}\sum^{[nt]}_{i=1}\rvert\varrho^{n}_{i}-\chi^{n}_{i}\rvert^{p}+\mathrm{o}_{\mathbb{P}}(1).
\]
Note that, by construction, $\varrho^{n}_{i}$ is $\mathscr{F}^{n}_{i}$-measurable
and independent of $\mathscr{F}^{n}_{i-1}$. Furthermore, $\chi^{n}_{i}$ is $\mathscr{F}^{n}_{i-1}$-measurable, adapted to $\mathscr{G}^{n}_{i-1}$,
and independent of $\mathscr{G}^{n}_{i-2}$. Hence, we may write
\begin{align*}
\frac{1}{n\Delta_{n}}\sum^{[nt]}_{i=1}\rvert\varrho^{n}_{i}-\chi^{n}_{i}\rvert^{p}= & \frac{[nt]}{n}\frac{1}{\Delta_{n}}\mathbb{E}(\rvert\varrho^{n}_{1}-\chi^{n}_{1}\rvert^{p})+\frac{1}{n\Delta_{n}}\sum^{[nt]}_{i=1}\{\mu^{n}_{p}(\chi^{n}_{i})-\mathbb{E}[\mu^{n}_{p}(\chi^{n}_{i})]\}\\
 & +\frac{1}{n\Delta_{n}}\sum^{[nt]}_{i=1}[\rvert\varrho^{n}_{i}-\chi^{n}_{i}\rvert^{p}-\mathbb{E}(\rvert\varrho^{n}_{i}-\chi^{n}_{i}\rvert^{p}\rvert\mathscr{F}^{n}_{i-1})]\\
=: & \frac{[nt]}{n}\frac{1}{\Delta_{n}}\mathbb{E}(\rvert\varrho^{n}_{1}-\chi^{n}_{1}\rvert^{p})+S^{n}_{1}+S^{n}_{2},
\end{align*}
where $\mu^{n}_{p}(x)=\mathbb{E}(\rvert\varrho^{n}_{1}-x\rvert^{p})$.
The von Bahr-Esseen inequality (see \citep[9.3.b]{LinBai10}) and
\eqref{eq:moment_est} now yield for $1<r\leq(1+\frac{\varepsilon}{p})\land2$
\[
\mathbb{E}(\rvert S^n_{i}\rvert^{r})\leq C_{r,p}(n\Delta_{n})^{1-r}\rightarrow0,\,\,i=1,2.
\]
Therefore,
\[
\frac{1}{\Delta_{n}}V^{n}_{p}(t)=\frac{[nt]}{n}\frac{1}{\Delta_{n}}\mathbb{E}(\rvert\varrho^{n}_{1}-\chi^{n}_{1}\rvert^{p})+\mathrm{o}_{\mathbb{P}}(1).
\]
Thus, to conclude the first part of the proof, we are left to show
that 
\[
\frac{1}{\Delta_{n}}\mathbb{E}(\rvert\varrho^{n}_{1}-\chi^{n}_{1}\rvert^{p})\rightarrow\mathfrak{K}_{p}I_{p}(f,a).
\]
If $p=2$, a standard argument on the characteristic function of ID
r.v.s shows that 
\[
\mathbb{E}(\rvert\varrho^{n}_{1}-\chi^{n}_{1}\rvert^{2})=\mathfrak{K}_{2}(\int^{\Delta_{n}}_{0}\int^{a(s)}_{0}\rvert f(s,x)\rvert^{p}\mathrm{d}x\mathrm{d}s+\int^{\infty}_{0}\int^{a(s)}_{a(s+\Delta_{n})}\rvert f(s,x)\rvert^{p}\mathrm{d}x\mathrm{d}s).
\]
Since $f$ is continuous, the Dominated Convergence Theorem easily gives
\begin{equation}
\frac{1}{\Delta_{n}}\int^{\Delta_{n}}_{0}\int^{a(s)}_{0}\rvert f(s,x)\rvert^{p}\mathrm{d}x\mathrm{d}s\to\int^{a(0)}_{0}\rvert f(0,x)\rvert^{p}\mathrm{d}x.\label{eq:conv_I_p(fa)_1}
\end{equation}
On the other hand, a change of variables results in
\[
\int^{\infty}_{0}\int^{a(s)}_{a(s+\Delta_{n})}\rvert f(s,x)\rvert^{p}\mathrm{d}x\mathrm{d}s=\int^{\infty}_{\Delta_{n}}\int^{u}_{u-\Delta_{n}}\rvert f(s,a(u))\rvert^{p}\mathrm{d}s\rvert a\rvert(\mathrm{d}u)+\mathrm{O}(\Delta^{2}_{n}).
\]
For fixed $u>\Delta_{n}$, continuity yields
\[
\frac{1}{\Delta_{n}}\int^{u}_{u-\Delta_{n}}\rvert f(s,a(u))\rvert^{p}\mathrm{d}s\rightarrow\rvert f(u,a(u))\rvert^{p}.
\]
Moreover, by \eqref{eq:mainestimate_f}
\[
\frac{1}{\Delta_{n}}\int^{u}_{u-\Delta_{n}}\rvert f(s,a(u))\rvert^{p}\mathrm{d}s\lesssim\rvert f(u,a(u))\rvert^{p}+\Delta_{n}\int^{u}_{u-\Delta_{n}}\rvert g(s,a(u))\rvert^{p}\mathrm{d}s.
\]
This means that the Generalised Dominated Convergence Theorem applies
and 
\begin{equation}
\frac{1}{\Delta_{n}}\int^{\infty}_{0}\int^{a(s)}_{a(s+\Delta_{n})}\rvert f(s,x)\rvert^{p}\mathrm{d}x\mathrm{d}s\rightarrow\int^{\infty}_{0}\rvert f(u,a(u))\rvert^{p}\rvert a\rvert(\mathrm{d}u).\label{eq:conv_I_p(fa)_2}
\end{equation}
Now, suppose that $p>2$, and as in \eqref{eq:def_Xc-XJ}, decompose
$\varrho^{n}_{1}-\chi^{n}_{1}=(\varrho^{c,n}_{1}-\chi^{c,n}_{1})+(\varrho^{J,n}_{1}-\chi^{J,n}_{1})$.
Lemma \eqref{estimates_incX} implies that 
\[
\rvert\mathbb{E}(\frac{1}{\Delta_{n}}\rvert\varrho^{n}_{1}-\chi^{n}_{1}\rvert^{p})^{1/p}-\mathbb{E}(\frac{1}{\Delta_{n}}\rvert\varrho^{J,n}_{1}-\chi^{J,n}_{1}\rvert^{p})^{1/p}\rvert\leq C\Delta^{\frac{p/2-1}{p}}_{n}\rightarrow0,
\]
so we may and do assume that $L$ has no Gaussian component. In what
follows we focus on showing Lemma \ref{lem:id-array} applies with
$F(x)=\rvert x\rvert^{p}$, $G(x)=C_p(1+x^2)^{p/2}$, $r_{n}=\Delta_{n}$, and $\xi_{n}=\varrho^{n}_{1}-\chi^{n}_{1}$
with Lévy measure $\nu_{n}$ satisfying
\begin{align*}
\int_{\mathbb{R}}\psi(y)\nu_{n}(\mathrm{d}y)=&\int_{\mathbb{R}}\int^{\Delta_{n}}_{0}\int^{a(s)}_{0}\psi(zf(s,x))\mathrm{d}x\mathrm{d}s\nu(\mathrm{d}z)\\
&+\int_{\mathbb{R}}\int^{\infty}_{0}\int^{a(s)}_{a(s+\Delta_{n})}\psi(-zf(s,x))\mathrm{d}x\mathrm{d}s\nu(\mathrm{d}z).
\end{align*}
If this were true, we would have that
\begin{align*}
    \frac{1}{\Delta_{n}}\mathbb{E}(\rvert\varrho^{n}_{1}-\chi^{n}_{1}\rvert^{p})=&\frac{\mathfrak{K}_{p}}{\Delta_{n}}\left(\int^{\Delta_{n}}_{0}\int^{a(s)}_{0}\rvert f(s,x)\rvert^{p}\mathrm{d}x\mathrm{d}s+\int^{\infty}_{0}\int^{a(s)}_{a(s+\Delta_{n})}\rvert f(s,x)\rvert^{p}\mathrm{d}x\mathrm{d}s\right)+\mathrm{o}(1)\\&\rightarrow\mathfrak{K}_{p}I_{p}(f,a),
\end{align*}
as required. Let us now see that Lemma \ref{lem:id-array} can be used. Condition \eqref{eq:char-bound} follows by \eqref{eq:conv_I_p(fa)_1}
and \eqref{eq:conv_I_p(fa)_2}. To verify \eqref{eq:tail}, note that 
\begin{align*}
\frac{1}{\Delta_{n}}\int_{\rvert y\rvert>m}
G(y)\nu_{n}(\mathrm{d}y)
&\lesssim\frac{1}{\Delta_{n}}
\int_{\rvert y\rvert>m}
\rvert y\rvert^{p}\nu_{n}(\mathrm{d}y)\\
&\leq\frac{m^{-\varepsilon}}{\Delta_{n}}
\int_{\mathbb{R}}\rvert y\rvert^{p+\varepsilon}
\nu_{n}(\mathrm{d}y)\lesssim m^{-\varepsilon},
\end{align*}
where in the last inequality we used the moment condition on
$\nu$ together with the estimates in \eqref{eq:estimate_inf}. Equation
\eqref{eq:UI} now follows from this and the Dominated Convergence
Theorem. 

Finally, suppose that
$X$ is purely Gaussian. Taking into consideration the last part of
Lemma \ref{estimates_incX}, we deduce just as above that in this
case
\begin{align*}
\frac{1}{\Delta^{p/2}_{n}}V^{n}_{p}(t) & =\frac{[nt]}{n}\frac{1}{\Delta^{p/2}_{n}}\mathbb{E}(\rvert\varrho^{n}_{1}-\chi^{n}_{1}\rvert^{p})+\mathrm{o}_{\mathbb{P}}(1)\\
 & =\frac{[nt]}{n}\mathfrak{m}_{p}\left[\frac{\sigma^{2}}{\Delta_{n}}\left(\int^{\Delta_{n}}_{0}\int^{a(s)}_{0}\rvert f(s,x)\rvert^{2}\mathrm{d}x\mathrm{d}s+\int^{\infty}_{0}\int^{a(s)}_{a(s+\Delta_{n})}\rvert f(s,x)\rvert^{2}\mathrm{d}x\mathrm{d}s\right)\right]^{p/2}\\
 & \rightarrow(\sigma^{2}I_{2}(f,a))^{p/2}\mathfrak{m}_{p}t,
\end{align*}
as claimed.\end{proof}

\subsection{Proof of Theorem \ref{CLT}}

In what is left of this section we suppress the time dependence on
$V^{n}_{p}(1)$ and write just $V^{n}_{p}$. The proof of Theorem
\ref{CLT} is based on the convergence of the sequence 
\[
\sqrt{n}(Y^{n}_{p_{1}},\ldots,Y^{n}_{p_{d}}),\,\,p_{i}\geq2,
\]
where 
\[
Y^{n}_{p}:=\Delta^{-\frac{p}{2}}_{n}V^{n}_{p}-(\sigma^{2}I_{2}(f,a))^{p/2}\mathfrak{m}_{p}.
\]
We aim at showing the
following:

\begin{theorem}\label{joitn_CLT_Vpi}Let Assumptions \ref{as:trawl} and \hyperref[as:cltkernel]{${\bf{CLTK}}$} hold and suppose that $n\Delta^{2}_{n}\to0$,
as $n\to\infty.$ Then, under (\ref{eq:null}), as $n\to\infty$
\[
\sqrt{n}(Y^{n}_{p_{1}},\ldots,Y^{n}_{p_{d}})\overset{d}{\rightarrow}(Y_{p_{1}},\ldots,Y_{p_{d}}),
\]
where $(Y_{p_{1}},\ldots,Y_{p_{d}})$ are centered and jointly Gaussian
with 
\[
\mathbb{E}(Y_{p_{k}}Y_{p_{l}})=(\sigma^{2}I_{2}(f,a))^{\frac{p_{k}+p_{l}}{2}}(\mathfrak{m}_{p_{k}+p_{l}}-\mathfrak{m}_{p_{k}}\mathfrak{m}_{p_{l}}),\,\,k,l=1,\ldots,d.
\]

\end{theorem}

\begin{proof}[Proof of Theorem \ref{CLT}:] The claimed convergence is a consequence of the previous theorem, the fact that
$$
T^{n}_{p}=\sqrt{n}\left[\varphi\left(\Delta^{-p}_{n}V^{n}_{2p},\Delta^{-\frac{p}{2}}_{n}V^{n}_{p}\right)-\varphi\left((\sigma^{2}I_{2}(f,a))^{p}\mathfrak{m}_{2p},(\sigma^{2}I_{2}(f,a))^{p/2}\mathfrak{m}_{p}\right)\right],$$
where $\varphi(x,y):=\frac{x}{y^2}$, and the Delta Method. \end{proof}

Before given a proof of Theorem \ref{joitn_CLT_Vpi} we make some observations.
First note that if $X$ is Gaussian, we may and do assume that $L\equiv\sigma W$
with $W$ a standard white noise in $\mathbb{R}^{2}$ with mean zero
and write 
\[
\Delta^{n}_{i}X=\sigma\int_{\mathbb{R}^{2}}F^{n}_{i}(q)W(\mathrm{d}q)=:\sigma W(F^{n}_{i}),
\]
where 
\begin{equation}
\begin{aligned}F^{n}_{i}(s,x) & :=f(i\Delta_{n}-s,x)\mathbf{1}{}_{A_{i\Delta_{n}}\backslash A_{(i-1)\Delta_{n}}}(s,x)\\
&-f((i-1)\Delta_{n}-s,x)\mathbf{1}_{A_{(i-1)\Delta_{n}}\backslash A_{i\Delta_{n}}}(s,x),\\
 & +[f(i\Delta_{n}-s,x)-f((i-1)\Delta_{n}-s,x)]\mathbf{1}_{A_{(i-1)\Delta_{n}}\cap A_{i\Delta_{n}}}(s,x).
\end{aligned}
\label{eq:Fi_decomp}
\end{equation}
Since $V^{n}_{p}$ is a functional of the isonormal Gaussian process
$\mathcal{W}=\{\int_{\mathbb{R}^{2}}h(q)W(\mathrm{d}q):h\in\mathcal{H}\}$
with $\mathcal{H}=L^{2}(\mathbb{R}^{2},\mathrm{Leb})$, with inner
product $\langle h,g\rangle_{\mathcal{H}}=\int_{\mathbb{R}^{2}}h(x)g(x)\mathrm{d}x$,
without loss of generality we may and do assume that $\mathcal{F}=\mathcal{F}^{\mathcal{W}}$,
where $\mathcal{F}^{\mathcal{W}}$ is the completion of the $\sigma$-algebra
generated by $\mathcal{W}$. The proof of Theorem \ref{joitn_CLT_Vpi}
is an ad-hoc adaptation of the Malliavin Calculus-based proof of the
Breuer-Major Theorem presented in Theorem 7.2.4 in \citet{Nourdin_Peccati_2012}.
Thus, we let $\tilde{F}^{n}_{i}:=F^{n}_{i}/u^{1/2}_{n}$ where
\begin{equation}
u_{n}:=\rVert F^{n}_{i}\rVert^{2}_{2}=\int^{\Delta_{n}}_{0}\int^{a(s)}_{0}\rvert f(s,x)\rvert^{2}\mathrm{d}x\mathrm{d}s+\int^{\infty}_{0}\int^{a(s)}_{a(s+\Delta_{n})}\rvert f(s,x)\rvert^{2}\mathrm{d}x\mathrm{d}s+\mathrm{O}(\Delta^{2}_{n}),\label{eq:def_un}
\end{equation}
and decompose
\[
\frac{1}{\Delta^{p/2}_{n}}V^{n}_{p}=\frac{\sigma^{p}}{n}\sum^{n}_{i=1}(\frac{u_{n}}{\Delta_{n}})^{p/2}\rvert W(\tilde{F}^{n}_{i})\rvert^{p}.
\]
Now, by using that 
\begin{equation}
\rvert x\rvert^{p}-\mathfrak{m}_{p}=\sum_{m\geq2}a_{m,p}H_{m}(x),\label{eq:hermite_expansion-1}
\end{equation}
where $a_{2,p}>0$ and $(H_{i})_{i\geq0}$ the Hermite polynomials,
we can use Theorem 2.2.7 in \citet{Nourdin_Peccati_2012} to decompose
\begin{equation}
\sqrt{n}Y^{n}_{p}=Z^{n}_{p}+B^{n}_{p},\label{eq:decomp_itint_bias_VCLT}
\end{equation}
with
\begin{align*}
Z^{n}_{p} & :=\sum_{m\geq2}I_{m}(h^{n}_{m,p});\\
B^{n}_{p} & :=\sigma^{p}\mathfrak{m}_{p}\sqrt{n}[(\frac{u_{n}}{\Delta_{n}})^{p/2}-(I_{2}(f,a))^{p/2}],
\end{align*}
where we have let
\[
h^{n}_{m,p}:=a_{m,p}\sigma^{p}(\frac{u_{n}}{\Delta_{n}})^{p/2}\frac{1}{\sqrt{n}}\sum^{n}_{i=1}(\tilde{F}^{n}_{i})^{\otimes m}.
\]
We recall the reader that for any $G=g_{1}\otimes\cdots\otimes g_{m}\in\mathcal{H}^{\otimes m}$
and $\tilde{G}=\tilde{g}_{1}\otimes\cdots\otimes\tilde{g}_{m}\in\mathcal{H}^{\otimes m}$
the $r$th contraction, with $r=1,\ldots,m-1$, of $G$ and $\tilde{G}$
is defined and denoted as 
\[
G\otimes_{r}\tilde{G}:=\langle g_{1},\tilde{g}_{1}\rangle_{\mathcal{H}}\cdots\langle g_{r},\tilde{g}_{r}\rangle_{\mathcal{H}}g_{r+1}\otimes\cdots\otimes g_{m}\otimes\tilde{g}_{r+1}\otimes\cdots\otimes\tilde{g}_{m}\in\mathcal{H}^{\otimes2(m-r)}.
\]

\begin{proof}[Proof of Theorem \ref{joitn_CLT_Vpi}:]
Based on \eqref{eq:decomp_itint_bias_VCLT} and according to Theorem
1 in \citet{BNCorcPodols09} we must check that 
\begin{enumerate}
\item For all $p\geq2$ 
\begin{equation}
B^{n}_{p}\rightarrow0,\,\,n\to\infty.\label{eq:bias_neg}
\end{equation}
\item For any $m\geq2$, and $k,l=1,\ldots,d$, as $n\rightarrow\infty$
\begin{equation}
\begin{aligned}m!\langle h^{n}_{m,p_{k}},h^{n}_{m,p_{l}}\rangle_{\mathcal{H}^{\otimes m}} & \rightarrow\Sigma^{m}_{k,l},\end{aligned}
\label{eq:AVAR}
\end{equation}
with 
\[
\sum_{m\geq2}\Sigma^{m}_{k,l}=(\sigma^{2}I_{2}(f,a))^{\frac{p_{k}+p_{l}}{2}}(\mathfrak{m}_{p_{k}+p_{l}}-\mathfrak{m}_{p_{k}}\mathfrak{m}_{p_{l}}).
\]
\item For any $m\geq2$, $k=1,\ldots,d$, and $r=1,\ldots,m-1$ 
\begin{align}
\rVert h^{n}_{m,p_{k}}\otimes_{r}h^{n}_{m,p_{k}}\rVert^{2}_{\mathcal{H}^{\otimes2(m-r)}} & \rightarrow0;\label{eq:Linderber_Feller}\\
\lim_{N\rightarrow\infty}\sup_{n\geq1}\sum_{m\geq N+1}m!\rVert h^{n}_{m,p_{k}}\rVert^{2}_{\mathcal{H}^{\otimes m}} & =0.\label{eq:Double_Approx_comd}
\end{align}
\end{enumerate}

\paragraph*{Proof of \eqref{eq:bias_neg}:} 
Since $\frac{u_{n}}{\Delta_{n}}$ is bounded and $p\geq2$, it is
enough to show that
\[
\frac{u_{n}}{\Delta_{n}}-I_{2}(f,a)=\mathrm{O}(\Delta_{n}).
\]
To do so, first note that thanks to \eqref{eq:def_un}, the continuity
of $f$, and the Lipschitz condition in $a$, we may write 
\[
\frac{u_{n}}{\Delta_{n}}-I_{2}(f,a)=E_{1,n}+E_{2,n}+\mathrm{O}(\Delta_{n}),
\]
where 
\begin{align*}
E_{1,n}:= & \frac{1}{\Delta_{n}}\int^{\Delta_{n}}_{0}\int^{a(s)}_{0}(\rvert f(s,x)\rvert^{2}-\rvert f(0,x)\rvert^{2})\mathrm{d}x\mathrm{d}s;\\
E_{2,n}:= & \frac{1}{\Delta_{n}}\int^{\infty}_{\Delta_{n}}\int^{u}_{(u-\Delta_{n})}(\rvert f(s,a(u))\rvert^{2}-\rvert f(u,a(u))\rvert^{2})\mathrm{d}s\rvert a\rvert(\mathrm{d}u).
\end{align*}
Now, Assumption \hyperref[as:cltkernel]{${\bf{CLTK}}$} implies that
\begin{equation}
\int^{\infty}_{0}\bar{g}(a(u))^{2}\rvert a\rvert(\mathrm{d}u)\leq\int^{1}_{0}\bar{g}(a(u))^{2}\rvert a\rvert(\mathrm{d}u)+\int_{-A}\bar{g}(x)^{2}\mathrm{d}s\mathrm{d}x<\infty,\label{eq:squared_int_gbar}
\end{equation}
and that \eqref{eq:mainestimate_f} can be strengthen as
\begin{equation}
\rvert f(s,a(u))\rvert\lesssim\rvert f(u,a(u))\rvert+\rvert(u-s)\bar{g}(a(u))\rvert.\label{eq:mainestimate_f-1}
\end{equation}
Thus,
\[
\rvert E_{1,n}\rvert\lesssim\frac{1}{\Delta_{n}}\int^{\Delta_{n}}_{0}\int^{a(s)}_{0}s\bar{g}(x)\mathrm{d}x\mathrm{d}s\lesssim\Delta_{n},
\]
and
\[
\rvert E_{2,n}\rvert\lesssim\Delta^{2}_{n}\int^{\infty}_{0}\bar{g}(a(u))^{2}\rvert a\rvert(\mathrm{d}u)+\Delta_{n}\int^{\infty}_{0}\rvert f(u,a(u))\rvert\bar{g}(a(u))\rvert a\rvert(\mathrm{d}u).
\]
That $\rvert E_{2,n}\rvert\lesssim\Delta_{n}$ holds, now follows
from the previous estimate, the Cauchy-Schwarz inequality, and \eqref{eq:squared_int_gbar}.

\paragraph*{Proof of \eqref{eq:AVAR}:}

Plainly,
\begin{equation}
\langle h^{n}_{m,p_{k}},h^{n}_{m,p_{l}}\rangle_{\mathcal{H}^{\otimes m}}=a_{m,p_{k}}a_{m,p_{l}}(\sigma^{2}\frac{u_{n}}{\Delta_{n}})^{\frac{p_{l}+p_{k}}{2}}(1+S_{n,m}),\label{eq:inner_prod_kernels}
\end{equation}
where
\[
S_{n,m}:=\frac{1}{n}\sum^{n}_{i\neq j,i,j=1}\left(\frac{1}{u_{n}}\langle F^{n}_{i},F^{n}_{j}\rangle_{\mathcal{H}}\right)^{m}.
\]
Since $\frac{u_{n}}{\Delta_{n}}\rightarrow I_{2}(f,a)$ and $\sum_{m\geq2}m!a_{m,p_{k}}a_{m,p_{l}}=\mathfrak{m}_{p_{k}+p_{l}}-\mathfrak{m}_{p_{k}}\mathfrak{m}_{p_{l}}$,
it is enough to show that for all $m\geq2$
\begin{equation}
S_{n,m}\rightarrow0.\label{eq:sum_mn_neglig}
\end{equation}
In view that $\frac{1}{u_{n}}\rvert\langle F^{n}_{i},F^{n}_{j}\rangle_{\mathcal{H}}\rvert\leq1$,
due to the Cauchy-Schwarz inequality, we may concentrate on the case
$m=2$. Using \eqref{eq:Fi_decomp}, we decompose 
\begin{equation}
\langle F^{n}_{i},F^{n}_{j}\rangle_{\mathcal{H}}=\sum^{3}_{\ell=1}(\mathbf{I}^{n,\ell}_{i,j}+\mathbf{I}^{n,\ell}_{j,i})+\mathrm{O}(\Delta^{2}_{n}),\label{eq:decomp_innerprod_FiFj}
\end{equation}
where the last estimate follows by Assumption \hyperref[as:cltkernel]{${\bf{CLTK}}$}.
Note also that $\mathbf{I}^{n,\ell}_{i,j}=0$ if $j<i$, and for $j>i$,
the continuity of $f$ and the boundedness of $a$, let us deduce
that
\begin{equation}
\begin{aligned}\frac{1}{u_{n}}\rvert\mathbf{I}^{n,1}_{i,j}\rvert\lesssim & \frac{1}{\Delta_{n}}\int^{(j-i)\Delta_{n}}_{(j-i-1)\Delta_{n}}\int^{a(s)}_{a(s+\Delta_{n})}\rvert f(s,x)\rvert\mathrm{d}x\mathrm{d}s;\\
\frac{1}{u_{n}}\rvert\mathbf{I}^{n,2}_{i,j}\rvert\lesssim & \int^{i\Delta_{n}}_{(i-1)\Delta_{n}}\int^{a(j\Delta_{n}-s)}_{0}\rvert f(t_{i}-s,x)\rvert\mathrm{d}x\mathrm{d}s\lesssim\Delta_{n};\\
\frac{1}{u_{n}}\rvert\mathbf{I}^{n,3}_{i,j}\rvert\lesssim & \int^{\infty}_{0}\int^{a(s)}_{a(s+\Delta_{n})}\rvert f(s,x)\rvert\mathrm{d}x\mathrm{d}s\lesssim\Delta_{n},
\end{aligned}
\label{eq:estimates_innerpFiFj}
\end{equation}
where in the last inequality we also used \eqref{eq:conv_I_p(fa)_2}
for $p=1$ (the same argument used there is valid for all $0<p\leq2$). Since $n\Delta^{2}_{n}\rightarrow0$, we trivially obtain
that $\frac{1}{n}\sum^{n}_{i\neq j,i,j=1}\left(\frac{1}{u_{n}}\rvert\mathbf{I}^{n,\ell}_{i,j}\rvert\right)^{2}\rightarrow0$
for $\ell=2,3$. Furthermore,
\[
\frac{1}{n}\sum^{n-1}_{i=1}\sum^{n}_{j=i+1}\left(\frac{1}{u_{n}}\rvert\mathbf{I}^{n,1}_{i,j}\rvert\right)^{2}\lesssim\sum^{n}_{k=1}\left(\frac{1}{\Delta_{n}}\int^{k\Delta_{n}}_{(k-1)\Delta_{n}}\int^{s+\Delta_{n}}_{s}\rvert f(s,a(u))\rvert\rvert a\rvert(\mathrm{d}u)\mathrm{d}s\right)^{2}.
\]
By applying \eqref{eq:mainestimate_f-1} we can estimate from above
the inner integral in the previous inequality by 
\[
\Delta_{n}\int^{(k+1)\Delta_{n}}_{(k-1)\Delta_{n}}(\rvert f(u,a(u))\rvert+\Delta_{n}\rvert\bar{g}(a(u))\rvert)\rvert a\rvert(\mathrm{d}u).
\]
We conclude from this and Assumption \hyperref[as:cltkernel]{${\bf{CLTK}}$}
that
\begin{align*}
\frac{1}{n}\sum^{n-1}_{i=1}\sum^{n}_{j=i+1}\left(\frac{1}{u_{n}}\rvert\mathbf{I}^{n,1}_{i,j}\rvert\right)^{2} & \lesssim\sum^{n}_{k=1}\left(\int^{k\Delta_{n}}_{(k-1)\Delta_{n}}\rvert f(u,a(u))\rvert\rvert a\rvert(\mathrm{d}u)\right)^{2}+\Delta_{n}\\
 & \leq\int^{\infty}_{0}\int^{([u/\Delta_{n}]+1)\Delta_{n}}_{[u/\Delta_{n}]\Delta_{n}}\rvert f(v,a(v))\rvert\rvert a\rvert(\mathrm{d}v)\rvert f(u,a(u))\rvert\rvert a\rvert(\mathrm{d}u)\\
 & +\Delta_{n}\rightarrow0,
\end{align*}
by the Dominated Convergence Theorem. This concludes the proof of
\eqref{eq:sum_mn_neglig}.

\paragraph*{Proof of \eqref{eq:Linderber_Feller} and \eqref{eq:Double_Approx_comd}:}

By \eqref{eq:inner_prod_kernels} and \eqref{eq:sum_mn_neglig}, there
is a constant independent of $n$ and $m$ such that 
\[
\rVert h^{n}_{m,p_{k}}\rVert^{2}_{\mathcal{H}^{\otimes m}}\leq C(a_{m,p_{k}})^{2}.
\]
Relation \ref{eq:Double_Approx_comd} now follows from this and the
fact that $\sum_{m\geq2}m!(a_{m,p_{k}})^{2}<\infty.$ Now, using that
\[
h^{n}_{m,p}\otimes_{r}h^{n}_{m,p}=(a_{m,p})^{2}\sigma^{2p}(\frac{u_{n}}{\Delta_{n}})^{p}\frac{1}{n}\sum^{n}_{i,j=1}(\tilde{F}^{n}_{i})^{\otimes m-r}\otimes(\tilde{F}^{n}_{j})^{\otimes m-r}(\langle\tilde{F}^{n}_{i},\tilde{F}^{n}_{j}\rangle_{\mathcal{H}})^{r},
\]
the fact that $\rvert\langle\tilde{F}^{n}_{i},\tilde{F}^{n}_{j}\rangle_{\mathcal{H}}\rvert\leq1$,
and \eqref{eq:sum_mn_neglig}, we deduce that
\[
\rVert h^{n}_{m,p}\otimes_{r}h^{n}_{m,p}\rVert^{2}_{\mathcal{H}^{\otimes2m-2r}}\lesssim S^{\prime,1}_{n}+S^{\prime,2}_{n}+S^{\prime,3}_{n}+\mathrm{O}(1/n),
\]
with
\begin{align*}
S^{\prime,1}_{n}:= & \frac{1}{n^{2}}\sum^{n}_{i^{\prime}\neq i\neq j,i,j,i^{\prime}=1}\rvert\langle\tilde{F}^{n}_{i},\tilde{F}^{n}_{j}\rangle_{\mathcal{H}}\rvert^{2}\rvert\langle\tilde{F}^{n}_{i^{\prime}},\tilde{F}^{n}_{i}\rangle_{\mathcal{H}}\rvert^{2};\\
S^{\prime,2}_{n}:= & \frac{1}{n^{2}}\sum^{n}_{i\neq i^{\prime}\neq j^{\prime};i^{\prime},j^{\prime},i=1}\rvert\langle\tilde{F}^{n}_{i^{\prime}},\tilde{F}^{n}_{j^{\prime}}\rangle_{\mathcal{H}}\rvert\rvert\langle\tilde{F}^{n}_{i},\tilde{F}^{n}_{i^{\prime}}\rangle_{\mathcal{H}}\rvert\rvert\langle\tilde{F}^{n}_{i},\tilde{F}^{n}_{j^{\prime}}\rangle_{\mathcal{H}}\rvert;\\
S^{\prime,3}_{n}:= & \frac{1}{n^{2}}\sum^{n}_{i\neq j\neq i^{\prime}\neq j^{\prime}i,j,i^{\prime},j^{\prime}=1}\rvert\langle\tilde{F}^{n}_{i},\tilde{F}^{n}_{j}\rangle_{\mathcal{H}}\rvert\rvert\langle\tilde{F}^{n}_{i^{\prime}},\tilde{F}^{n}_{j^{\prime}}\rangle_{\mathcal{H}}\rvert\rvert\langle\tilde{F}^{n}_{i},\tilde{F}^{n}_{i^{\prime}}\rangle_{\mathcal{H}}\rvert\rvert\langle\tilde{F}^{n}_{j},\tilde{F}^{n}_{j^{\prime}}\rangle_{\mathcal{H}}\rvert.
\end{align*}
Several applications of \eqref{eq:decomp_innerprod_FiFj} and the
estimates \eqref{eq:estimates_innerpFiFj} let us conclude that $S^{\prime,\jmath}_{n}=\mathrm{O}(1/n)$,
for $\jmath=1,2,3$, which is enough for \eqref{eq:Linderber_Feller}.
\end{proof}
\bibliography{bibSept26}
\end{document}